\documentclass[11pt,a4paper]{amsart}
\usepackage[margin=28mm]{geometry}
\usepackage{amssymb,mathtools}
\usepackage[numbers,sort&compress]{natbib}
\usepackage[hidelinks]{hyperref}
\hypersetup{pdftitle={Centers, ideals, and graded extensions of modular lattice vertex algebras},pdfauthor={Haihua Huang}}
\numberwithin{equation}{section}
\newtheorem{theorem}{Theorem}[section]
\newtheorem{proposition}[theorem]{Proposition}
\newtheorem{lemma}[theorem]{Lemma}
\newtheorem{corollary}[theorem]{Corollary}
\theoremstyle{remark}
\newtheorem{example}[theorem]{Example}
\newtheorem{remark}[theorem]{Remark}
\newcommand{\one}{\mathbf 1}
\newcommand{\ZZ}{\mathbb Z}
\newcommand{\QQ}{\mathbb Q}

\newcommand{\gr}{\operatorname{gr}}
\newcommand{\wt}{\operatorname{wt}}

\newcommand{\ord}{v_p}

\title[Centers, ideals, and graded extensions]{Centers, ideals, and graded extensions of modular lattice vertex algebras}
\author{Haihua Huang}
\begin{document}
\begin{abstract}
Let \(V\) be the reduction modulo an odd prime \(p\) of the standard integral form of the vertex algebra of a positive definite even lattice. We determine its center \(Z\) and show that intersection with \(Z\) gives a bijection between the ideals of \(V\) and the ideals of \(Z\) stable under all translation operators. The radical of the reduced invariant form is the unique maximal graded ideal. If \(p\) divides the discriminant, there are infinitely many maximal ideals that are not graded. Let \(S\) be the quotient by the radical. Using integral lifts of Witt monomials, we identify the associated graded vertex algebra for the filtration defined by the pairing with the tensor product of \(S\) and the associated graded vertex algebra of \(Z\). A reduced classical coset module has a nonzero quotient on which the action factors through \(S\) exactly when the coset has order prime to \(p\). For every integer \(h\), we compute the extension group \(\operatorname{Ext}^1\) of \(S\) by its shift by \(h\) in the category of graded \(V\)-modules. For the shift by one, the dimensions of the successive quotients of the induced filtration on the extension group determine the \(p\)-primary part of the discriminant group up to isomorphism.
\end{abstract}
\maketitle

\section{Introduction}

Let \(L\) be a positive definite even lattice of rank \(d\), let \(L^*\) be its dual lattice, and fix an odd prime \(p\). Put \(R=\ZZ_{(p)}\) and \(k=R/pR\). Let \(V_R\) be the standard integral form over \(R\) of the lattice vertex algebra and put \(V=V_R/pV_R\). Huang and Jing~\citep{HJ} studied the Schur function basis of the integral form and the action of divided powers of vertex operator modes. Griess and Lam~\citep{GL} determined the radical of the reduced invariant form and described the quotient as a vector space. When \(p\mid\det L\), is the radical the only maximal ideal? What information about \(L^*/L\) can be recovered from extensions of the quotient?

The integral invariant pairing defines a decreasing filtration \(J^a\) of \(V\), beginning with \(J^0=V\) and the radical \(J^1\) of the reduced form. Put \(S=V/J^1\). We study both questions through the center \(Z\) of \(V\). Let \(d_1,\ldots,d_d\) be the diagonal entries in the Smith normal form of a Gram matrix of \(L\). Write \(s_i=v_p(d_i)\) for the exponent of \(p\) in \(d_i\) and put \(q_i=p^{s_i}\). In terms of the coefficients \(c_{i,n}\) of the normalized series defined in Section~\ref{sec:center}, Theorem~\ref{thm:center}\textup{(i)} gives
\[
 Z=k[c_{i,n}\mid 1\le i\le d,\ n\ge1,\ q_i\nmid n].
\]
Under multiplication and the translation operators, the elements \(c_{i,p^j}\) with \(0\le j<s_i\) form a minimal generating set of cardinality \(v_p(\det L)\) (Corollary~\ref{cor:hasse}).

By Theorem~\ref{thm:ideals}, intersection with \(Z\) gives a bijection between the two-sided ideals of \(V\) and the ideals of \(Z\) stable under all translation operators. The radical \(J^1\) is maximal and is the unique maximal ideal graded by weight (Corollary~\ref{cor:quotcenter} and Lemma~\ref{lem:stable}). Thus \(S\) is simple. The uniqueness assertion in the abstract and introduction of Griess and Lam~\citep{GL} holds for maximal ideals graded by weight. If \(p\mid\det L\), Theorem~\ref{thm:ungraded} gives infinitely many maximal ideals over \(k\) that are not graded by weight.

Hill~\citep{Hill} related certain Shapovalov forms to pairings on symmetric functions and computed their elementary divisors in a range of parameters. Evseev~\citep{Evseev} obtained the general formula for the symmetric function pairing used here. To determine how the modes act on the successive quotients, we construct integral lifts that reduce to prescribed Witt monomials up to sign. Theorem~\ref{thm:basis} gives their exact filtration degrees and a basis of each \(J^a\).

Write \(\gr Z\) for the associated graded vertex algebra of \(Z\) with respect to \(Z^{(a)}=Z\cap J^a\). By Theorem~\ref{thm:graded}, multiplication by central vectors induces an isomorphism of vertex algebras
\begin{equation}\label{eq:intrograded}
 S\otimes_k\gr Z \longrightarrow \gr_J V
\end{equation}
preserving weight and filtration degree. Under the \((-1)\)-product, \(\gr Z\) is a tensor product of copies of \(k[\xi]/(\xi^p)\). If \(p\mid\det L\), then \(\gr Z\) requires generators of arbitrarily large filtration degree even under multiplication and the translation operators (Proposition~\ref{prop:trunc}).

Each successive quotient is a direct sum of shifts of \(S\) as a graded \(V\)-module. Yet if \(p\mid\det L\), the exact sequence of \(V\)-modules
\[
 0\longrightarrow J^{a+1}/J^{a+2}\longrightarrow J^a/J^{a+2}
 \longrightarrow J^a/J^{a+1}\longrightarrow0
\]
does not split for any \(a\ge0\) (Theorem~\ref{thm:nonsplit}). Under the same hypothesis the map \(V/J^2\to S\) has no section as a homomorphism of vertex algebras (Theorem~\ref{prop:vertex-section}).

Which classical coset modules give rise to modules over \(S\)? Zhao and Mu~\citep{ZM} studied the irreducibility of classical coset modules over an algebraically closed field, in particular when \(p\nmid\det L\). Over the same field, Mu and Zhao~\citep{MZ} showed that for a root lattice of type \(A_n\) with \(p\mid n+1\), the quotients of the reduced coset modules by the radicals of their bilinear forms are irreducible, and that their actions factor through the simple quotient of the lattice vertex algebra precisely for cosets of order prime to \(p\). They also classified the irreducible \(\mathbb N\)-graded modules of the simple quotient when \(v_p(n+1)=1\). Over \(k\), the reduced module for \(\beta+L\in L^*/L\) admits a nonzero quotient on which the action factors through \(S\) exactly when the coset has order prime to \(p\). For each such coset the largest quotient with this property is an irreducible weak \(S\)-module. Distinct such cosets give nonisomorphic weak modules (Proposition~\ref{prop:coset}).

We return to extensions of \(S\). For \(h\in\ZZ\), set \(S\langle h\rangle_j=S_{j-h}\). Write \(E(h)=\operatorname{Ext}^1_{V,\mathrm{gr}}(S,S\langle h\rangle)\), where the extensions are taken in the category of lower bounded \(\ZZ\)-graded \(V\)-modules with finite-dimensional homogeneous subspaces and degree-preserving maps. Let \(Z_+\) be the positive weight ideal of \(Z\). By Theorem~\ref{thm:ext}, \(E(0)=0\), and for \(h\ne0\) we have
\[
 E(h)\cong\bigl((Z_+/Z_+^2)_{|h|}\bigr)^*,
\]
where the square is taken in \(Z\) and the star denotes the \(k\)-linear dual. For nonnegative shifts we lift the vacuum by comparing two orders of three lattice vertex operators. Graded duality gives the negative shifts.

For \(a\ge0\), let \(E_a(h)\) consist of the classes for which the action on the middle term factors through \(V/J^{a+1}\). These subspaces increase from zero to \(E(h)\). By Theorem~\ref{prop:detect}, for \(h\ne0\) and \(a\ge1\),
\[
 \dim_k\bigl(E_a(h)/E_{a-1}(h)\bigr)=\#\{i\mid s_i=v_p(|h|)+a\}.
\]
Thus for \(h=1\) the dimension at step \(a\) is the multiplicity of \(\ZZ/p^a\ZZ\) in the \(p\)-primary part of \(L^*/L\). The dimensions of the groups \(E(p^r)\) for \(r\ge0\) determine the same multiplicities (Corollary~\ref{cor:recover}).

\section{Integral forms and vertex operators}

Let \(L\) be a positive definite even lattice of rank \(d\), with pairing \((\ ,\ )\). Choose two integral bases \(e_1,\ldots,e_d\) and \(f_1,\ldots,f_d\) such that the matrix of the pairing with respect to these bases is in Smith normal form:
\[
(e_i,f_j)=d_i\delta_{ij},\qquad 0<d_1\mid d_2\mid\cdots\mid d_d.
\] For each \(1\le i\le d\), write \(d_i=p^{s_i}u_i\) with \(s_i\ge0\) and \(p\nmid u_i\), and put \(q_i=p^{s_i}\). We write \(\ord(n)\) for the exponent of \(p\) in a nonzero integer \(n\). For \(\mu\in L\), write \(\mu(n)\) for the corresponding Heisenberg modes. Define the complete symmetric functions \(h_n(\mu)\) by
\[
 H_\mu(t)=\sum\limits_{n\ge0} h_n(\mu)t^n
       =\exp\left(\sum\limits_{n\ge1}\frac{\mu(-n)}{n}t^n\right).
\]
As an \(R\)-module, the integral form in \citep{HJ} is given by
\[
 V_R=\bigoplus\limits_{\gamma\in L}M(1)_R e^\gamma,\qquad
 M(1)_R=R[h_n(e_i)\mid 1\le i\le d,\ n\ge1].
\]
Here \(M(1)_R\) denotes the polynomial ring over \(R\) in the indicated complete symmetric functions.
The same polynomial algebra is obtained if the basis \(\{e_i\}\) is replaced by \(\{f_i\}\). Indeed \(H_{\mu+\mu'}=H_{\mu}H_{\mu'}\) and \(H_{-\mu}=H_\mu^{-1}\). We use the same notation for the images of these series in characteristic \(p\), and write \(M(1)_k=M(1)_R/pM(1)_R\). In expressions involving a group element \(e^\gamma\), the index \(\gamma\) is the degree with respect to the natural \(L\)-grading. The cocycle factors in products of these group elements are signs.

Fix a bimultiplicative cocycle \(\epsilon:L\times L\to\{\pm1\}\) with
\[
 \epsilon(0,\alpha)=\epsilon(\alpha,0)=1,\qquad
 \epsilon(\alpha,\alpha)=(-1)^{\frac{(\alpha,\alpha)}{2}},\qquad
 \frac{\epsilon(\alpha,\beta)}{\epsilon(\beta,\alpha)}=(-1)^{(\alpha,\beta)}.
\]
For instance, take the indicated diagonal values on the ordered basis \(e_i\), set the entries above the diagonal to \(1\) and those below it to \((-1)^{(e_i,e_j)}\), and extend multiplicatively in each argument. For \(\alpha=\sum\limits_i a_i e_i\), the congruence \(a_i^2\equiv a_i\pmod 2\) gives
\[
 \epsilon(\alpha,\alpha)
 =(-1)^{\sum\limits_i a_i\frac{(e_i,e_i)}{2}
         +\sum\limits_{i<j}a_i a_j(e_i,e_j)}
 =(-1)^{\frac{(\alpha,\alpha)}{2}}.
\]
Then \(e^\alpha e^\beta=\epsilon(\alpha,\beta)e^{\alpha+\beta}\) and
\[
 \epsilon(\alpha,\beta)\epsilon(\alpha+\beta,\delta)
 =\epsilon(\beta,\delta)\epsilon(\alpha,\beta+\delta).
\]
For a fixed coset representative \(\beta\in L^*\), we use \(e^\alpha e^{\beta+\delta}=\epsilon(\alpha,\delta)e^{\beta+\alpha+\delta}\) for \(\alpha,\delta\in L\).

We use the convention of \citep{HJ}. Over \(\QQ\) the lattice vertex operator is
\[
 Y(e^\alpha,z)=H_\alpha(z)E^+(-\alpha,z)e^\alpha z^{\alpha(0)},
 \qquad E^+(-\alpha,z)=\exp\!\left(-\sum\limits_{n\ge1}\frac{\alpha(n)}{n}z^{-n}\right).
\]
Here \(H_\alpha(z)=E^-(-\alpha,z)\) in the notation of \citep{HJ}, and
\[
 h_n(\alpha)\in M(1)_R\subset V_R.
\]
The operator \(e^\alpha\) acts by twisted multiplication, while \(\alpha(0)\) acts on the subspace of \(L\)-degree \(\gamma\) as multiplication by \((\alpha,\gamma)\).

For \(\alpha,\mu\in L\), we compute \(E^+(-\alpha,z)H_\mu(t)\) over \(\QQ\). The relations
\[
 [\alpha(m),\mu(-n)]=m(\alpha,\mu)\delta_{m,n}\qquad(m,n\ge1)
\]
give a scalar commutator in the following calculation. Since the positive modes annihilate the vacuum, we obtain
\begin{equation}\label{eq:shiftH}
\begin{aligned}
 E^+(-\alpha,z)H_\mu(t)
 &=\exp\!\left(
 \left[-\sum\limits_{m\ge1}\frac{\alpha(m)}{m}z^{-m},
       \sum\limits_{n\ge1}\frac{\mu(-n)}{n}t^n\right]\right)H_\mu(t)\\
 &=\exp\!\left(-(\alpha,\mu)
       \sum\limits_{n\ge1}\frac{(t/z)^n}{n}\right)H_\mu(t)\\
 &=\left(1-\frac{t}{z}\right)^{(\alpha,\mu)}H_\mu(t).
\end{aligned}
\end{equation}
Over \(\QQ\), the exponent defining \(E^+(-\alpha,z)\) acts as a derivation on the polynomial algebra in the negative modes. Its exponential therefore preserves products. Taking the coefficient of \(t^n\) in \eqref{eq:shiftH} gives
\[
 E^+(-\alpha,z)h_n(\mu)
 =\sum\limits_{r=0}^n(-1)^r\binom{(\alpha,\mu)}{r}z^{-r}h_{n-r}(\mu)
 \qquad(n\ge0).
\]
The binomial coefficients are integers even when \((\alpha,\mu)<0\). Applying this formula to the polynomial generators \(h_n(e_i)\) gives an \(R\)-algebra homomorphism \(M(1)_R\to M(1)_R[z^{-1}]\). After reduction, for every \(b\in M(1)_k\) we have
\[
 E^+(-\alpha,z)b\in M(1)_k[z^{-1}],\qquad
 \left.E^+(-\alpha,z)b\right|_{z^{-1}=0}=b.
\]

Write \(H_i=H_{e_i}\) for \(1\le i\le d\). We now compute the action of the vertex operators associated with vectors in \(M(1)_R\) on the lattice coset modules.

\begin{lemma}\label{lem:osc}
Let \(L^*\) be the dual lattice, \(\beta\in L^*\) and \(\gamma\in\beta+L\). For \(\mu_1,\ldots,\mu_l\in L\) put \(P=\prod\limits_{a=1}^l H_{\mu_a}(w_a)\). For each \(b\in M(1)_R\) we have
\[
 Y(b,z)(P e^\gamma)=\Phi_{\gamma,P}(b)\,P e^\gamma,
\]
where \(\Phi_{\gamma,P}\) is the \(R\)-algebra homomorphism from \(M(1)_R\) to \(M(1)_R((z))[[w_1,\ldots,w_l]]\) given, for \(\mu\in L\), by
\[
 \Phi_{\gamma,P}(H_\mu(t))=
 \frac{H_\mu(z+t)}{H_\mu(z)}
 \left(1+\frac{t}{z}\right)^{(\mu,\gamma)}
 \prod\limits_{a=1}^l
 \left(\frac{1-\frac{w_a}{z+t}}{1-\frac{w_a}{z}}\right)^{(\mu,\mu_a)}.
\]
We expand in nonnegative powers of \(t\) and the \(w_a\). The same formulas hold after reduction modulo \(p\).
\end{lemma}

\begin{proof}
Work first over \(\QQ\). By \citep{HJ}, for \(\mu_1,\ldots,\mu_k\in L\) and \(n_1,\ldots,n_k\ge1\), we have
\[
Y\bigl(\mu_1(-n_1)\cdots\mu_k(-n_k)\mathbf1,z\bigr)
=
:\prod_{j=1}^k
\frac{1}{(n_j-1)!}\partial_z^{n_j-1}\mu_j(z):,
\qquad
\mu_j(z)=\sum_{m\in\ZZ}\mu_j(m)z^{-m-1}.
\]
For \(m>0\), using
\[
 [\mu(m),\mu_a(-n)]=m(\mu,\mu_a)\delta_{m,n},
 \qquad \mu(m)e^\gamma=0
\]
for \(n>0\) and \(1\le a\le l\), we obtain
\[
 \mu(m)P e^\gamma=\left(\sum\limits_{a=1}^l(\mu,\mu_a)w_a^m\right)P e^\gamma.
\]
In the normally ordered product, each nonnegative mode acts on \(P e^\gamma\) by a scalar series, and the negative modes act by multiplication. For this fixed vector, the resulting substitution is therefore multiplicative on \(M(1)_R\).

For \(H_\mu(t)\), the exponent is obtained by applying the same substitution to
\[
 \int_0^t\mu(z+x)\,dx
 =\sum_{j\ge0}\frac{t^{j+1}}{(j+1)!}\partial_z^j\mu(z)
 =\sum_{n\ge1}\frac{t^n}{n!}\partial_z^{n-1}\mu(z),
\]
where the integral denotes termwise formal integration. The contributions to the exponent from the modes \(\mu(n)\) with \(n<0\), \(n=0\) and \(n>0\) are, respectively, as follows.
\[
 \sum_{n\ge1}\frac{\mu(-n)}{n}\bigl((z+t)^n-z^n\bigr),\qquad
 (\mu,\gamma)\log\left(1+\frac tz\right),
\]
and
\[
 \sum_{a=1}^l(\mu,\mu_a)\sum_{m\ge1}
 \frac{w_a^m}{m}\bigl(z^{-m}-(z+t)^{-m}\bigr).
\]
Exponentiating these expressions gives, respectively,
\[
 \frac{H_\mu(z+t)}{H_\mu(z)},\qquad
 \left(1+\frac tz\right)^{(\mu,\gamma)},\qquad
 \prod_{a=1}^l
 \left(\frac{1-\frac{w_a}{z+t}}{1-\frac{w_a}{z}}\right)^{(\mu,\mu_a)}.
\]
Since \((\mu,\gamma),(\mu,\mu_a)\in\mathbb Z\), the binomial expansions of the last two factors have integral coefficients. The first factor also has coefficients in \(M(1)_R((z))\), since \(H_\mu(z)\) has constant term \(1\). Thus the substitution is defined over \(R\); as the coefficients of the \(H_i\) generate \(M(1)_R\), it extends to \(M(1)_R\) and passes to \(k\).
\end{proof}

\section{The center of the reduced lattice vertex algebra}\label{sec:center}

The center of a vertex algebra \(U\) is the subspace of vectors \(v\) such that \(a_n v=0\) for all \(a\in U\) and \(n\ge0\). This definition requires no conformal vector. Write \(D(z)a=Y(a,z)\one\) and \(D(z)=\sum\limits_{n\ge0}D^{(n)}z^n\). For a central vector \(c\) and \(a\in U\), we have
\[
 Y(c,z)a=D(z)Y(a,-z)c\in U[[z]],
 \qquad
 [c_m,a_n]=\sum\limits_{j\ge0}\binom mj(c_j a)_{m+n-j}=0
 \quad(m,n\in\ZZ).
\] The center is a commutative algebra under the \((-1)\)-product. The operators \(D^{(n)}\) are called the translation operators.

We first characterize the center by the substitutions in \eqref{eq:shiftH}.
\begin{lemma}\label{lem:center-invariants}
The center of \(V\) is the space of common invariants
\[
 Z=\{b\in M(1)_k\mid E^+(-\alpha,z)b=b\ \text{for all }\alpha\in L\}.
\]
\end{lemma}
\begin{proof}
For \(\alpha,\gamma\in L\) and \(b\in M(1)_k\), twisted multiplication and the action of \(\alpha(0)\) give
\begin{equation}\label{eq:exp}
 Y(e^\alpha,z)(b e^\gamma)
 =\epsilon(\alpha,\gamma)z^{(\alpha,\gamma)}
 H_\alpha(z)(E^+(-\alpha,z)b)e^{\alpha+\gamma}.
\end{equation}
Write \(c=\sum\limits_{\delta\in L} b_\delta e^\delta\in Z\), where \(b_\delta\in M(1)_k\). Suppose that \(b_\gamma\ne0\) for some \(\gamma\ne0\). Only this summand contributes to the component of \(L\)-degree zero in \(Y(e^{-\gamma},z)c\). This component is
\[
 \epsilon(-\gamma,\gamma)z^{-(\gamma,\gamma)}
 H_{-\gamma}(z)(E^+(\gamma,z)b_\gamma)e^0.
\]
The polynomial \(E^+(\gamma,z)b_\gamma\) in \(z^{-1}\) has constant term \(b_\gamma\ne0\). If its lowest exponent of \(z\) is \(m\le0\), then the lowest exponent in the displayed component is \(m-(\gamma,\gamma)<0\), since \(H_{-\gamma}(0)=1\) and \(L\) is positive definite. This contradicts \(Y(e^{-\gamma},z)c\in V[[z]]\). Thus \(Z\subseteq M(1)_k\).

For \(b\in M(1)_k\), set \(\gamma=0\) in \eqref{eq:exp}. Since \(H_\alpha(z)\) is a unit in \(M(1)_k[[z]]\),
\[
 \begin{aligned}
 Y(e^\alpha,z)b\in V[[z]]
 &\Longleftrightarrow E^+(-\alpha,z)b\in M(1)_k[[z]]\\
 &\Longleftrightarrow E^+(-\alpha,z)b=b.
 \end{aligned}
\]
The last equivalence follows from the polynomial expression in \(z^{-1}\) and its constant term. In particular, every central vector is fixed by all these substitutions.

Conversely, suppose \(E^+(-\alpha,z)b=b\) for all \(\alpha\in L\). Put
\[
 S_b=\{a\in V\mid a_n b=0\ \text{for all }n\ge0\}.
\]
Then \(\one\in S_b\), and the equivalence above gives \(e^{\pm e_i}\in S_b\) for \(1\le i\le d\). For \(a,c\in S_b\), \(m\in\ZZ\) and \(n\ge0\), the iterate identity gives
\[
 \begin{aligned}
 (a_m c)_n b
 &=\sum\limits_{j\ge0}(-1)^j\binom mj
 \bigl(a_{m-j}c_{n+j}b-(-1)^m c_{m+n-j}a_jb\bigr)\\
 &=0.
 \end{aligned}
\]
Thus \(S_b\) is closed under all products. By Huang and Jing~\citep{HJ}, the vectors \(e^{\pm e_i}\) generate the standard integral form \(V_{\ZZ}\) over \(\ZZ\). The vectors obtained by applying their modes successively to the vacuum span \(V_{\ZZ}\). Their images therefore span \(V=k\otimes_{\ZZ}V_{\ZZ}\). Hence \(S_b=V\) and \(b\in Z\).
\end{proof}

To construct common invariants, we first consider the action of \(E^+(-f_i,z)\) on the series \(H_j(t)\). By \eqref{eq:shiftH}, \(E^+(-f_i,z)\) fixes \(H_j(t)\) for \(j\ne i\), and in characteristic \(p\) we have
\[
 E^+(-f_i,z)H_i(t)=\left(1-\frac{t}{z}\right)^{d_i}H_i(t)
 =\left(1-\frac{t^{q_i}}{z^{q_i}}\right)^{u_i}H_i(t).
\]
The second equality follows from \(d_i=q_i u_i\) and \((1-x)^p=1-x^p\). To cancel the factor multiplying \(H_i(t)\), we use the fact that it involves only powers of \(t^{q_i}\).

For a commutative \(k\)-algebra \(A\) and \(1\le i\le d\), let \(P_i:A[[t]]\to A[[t]]\) be the projection
\[
 P_i\left(\sum\limits_{n\ge0}a_nt^n\right)
 =\sum\limits_{n\ge0}a_{nq_i}t^{nq_i}.
\]
For \(j\ge0\), multiplication by \(t^{jq_i}\) preserves exponents modulo \(q_i\). Comparing coefficients therefore gives
\begin{equation}\label{eq:projection}
 P_i(FG)=F P_i(G)
 \qquad(F\in A[[t^{q_i}]],\ G\in A[[t]]).
\end{equation}
In particular, if \(F\) and \(P_i(G)\) are units, then \(\frac{FG}{P_i(FG)}=\frac{G}{P_i(G)}\). Taking \(A=M(1)_k\) and \(G=H_i(t)\), we define
\[
 H_{i,0}(u)=\sum\limits_{j\ge0}h_{jq_i}(e_i)u^j,\qquad
 P_i(H_i(t))=H_{i,0}(t^{q_i}),
\]
\[
 C_i(t)=\frac{H_i(t)}{P_i(H_i(t))}
       =\frac{H_i(t)}{H_{i,0}(t^{q_i})}
       =1+\sum\limits_{\substack{n\ge1\\q_i\nmid n}}c_{i,n}t^n.
\]
Since \(H_{i,0}(0)=1\), we have \(H_{i,0}(t^{q_i})^{-1}\in M(1)_k[[t^{q_i}]]\). Thus
\[
 C_i(t)-1=
 H_{i,0}(t^{q_i})^{-1}
 \sum\limits_{\substack{n\ge1\\q_i\nmid n}}h_n(e_i)t^n
 \in M(1)_k[[t]].
\]
For \(q_i\nmid n\), comparison of coefficients in \(H_i(t)=C_i(t)H_{i,0}(t^{q_i})\) gives
\[
 h_n(e_i)=c_{i,n}+
 \sum\limits_{0<jq_i<n}h_{jq_i}(e_i)c_{i,n-jq_i}.
\]
For \(q_i\mid n\), the coordinate \(h_n(e_i)\) is unchanged. This triangular change of variables shows that the \(c_{i,n}\) with \(q_i\nmid n\), together with the \(h_{jq_i}(e_i)\) for \(j\ge1\), freely generate \(M(1)_k\) as a polynomial algebra.

To prove that every common invariant is a polynomial in the \(c_{i,n}\), we use the following lemma. It allows us to treat the first \(N\) coefficients of positive degree in the product below as indeterminates in polynomial identities.
\begin{lemma}\label{lem:parameters}
Let \(N,r\in\ZZ_{\ge1}\) with \(p\nmid r\), and let \(\lambda_1,\ldots,\lambda_N\) be indeterminates. Define \(b_j\) by
\[
 \left(\prod\limits_{\nu=1}^N(1-\lambda_\nu u)\right)^r
 \equiv 1+\sum\limits_{j=1}^N b_j u^j\pmod{u^{N+1}}.
\]
For any commutative \(k\)-algebra \(A\), the following map is injective.
\[
 A[X_1,\ldots,X_N]\longrightarrow A[\lambda_1,\ldots,\lambda_N],
 \qquad X_j\longmapsto b_j .
\]
\end{lemma}
\begin{proof}
Write
\[
 \prod\limits_{\nu=1}^N(1-\lambda_\nu u)
 =1+\sum\limits_{j=1}^N a_j u^j.
\]
The \(a_j\) are the elementary symmetric polynomials up to sign, so they are algebraically independent over \(k\). By definition of the \(b_j\),
\[
 \left(1+\sum\limits_{j=1}^N a_j u^j\right)^r
 \equiv 1+\sum\limits_{j=1}^N b_j u^j
 \pmod{u^{N+1}}.
\]
The terms involving \(a_j\) in the coefficient of \(u^j\) contribute \(r a_j\). All other terms involve only \(a_1,\ldots,a_{j-1}\). Thus for suitable polynomials \(T_j\) we have
\[
 b_j=r a_j+T_j(a_1,\ldots,a_{j-1}),
 \qquad
 \det\left(\frac{\partial b_j}{\partial a_i}\right)_{j,i=1}^N
 =r^N\in k^\times.
\]
Since \(r\in k^\times\), these triangular relations recover \(a_1,\ldots,a_N\) successively from \(b_1,\ldots,b_N\). Hence
\[
 k[a_1,\ldots,a_N]=k[b_1,\ldots,b_N],
\]
so \(b_1,\ldots,b_N\) are algebraically independent over \(k\). Tensoring the resulting injection over the field \(k\) with \(A\) preserves injectivity, including when \(A\) has zero divisors.
\end{proof}

We can now determine the center of \(V\), its action on the \(L\)-homogeneous subspaces and the translation operators on the center.
\begin{theorem}\label{thm:center}
\textup{(i)} The center \(Z\) of \(V\) lies in \(M(1)_k\), and
\[
 Z=k[c_{i,n}\mid 1\le i\le d,\ n\ge1,\ q_i\nmid n].
\]
The indicated generators are algebraically independent over \(k\).

\textup{(ii)} For \(c\in Z\), \(b\in M(1)_k\) and \(\gamma\in L\),
\[
 Y(c,z)(b e^\gamma)=(D(z)c)b e^\gamma.
\]
In particular, \(c_{-1}(b e^\gamma)=cb e^\gamma\). Thus the \((-1)\)-product on \(Z\) agrees with multiplication in \(M(1)_k\).

\textup{(iii)} For \(1\le i\le d\), the translation operators on \(Z\) satisfy
\[
 D(z)C_i(t)=\frac{C_i(t+z)}{P_i(C_i(t+z))}.
\]
\end{theorem}

\begin{proof}
\textit{(i) Determination of the center.}
By Lemma~\ref{lem:center-invariants}, it suffices to compute the common invariants. Write \(\alpha=\sum\limits_j a_jf_j\). Since \((\alpha,e_i)=q_i u_i a_i\), equation~\eqref{eq:shiftH} and the Frobenius identity give
\[
 E^+(-\alpha,z)H_i(t)=F_i(t,z)H_i(t),\qquad
 F_i(t,z)=\left(1-\frac{t^{q_i}}{z^{q_i}}\right)^{u_i a_i}.
\]
The series \(F_i(t,z)\) is a unit in \(k[z^{-1}][[t^{q_i}]]\), even when \(a_i<0\). The substitution acts on coefficients and hence commutes with \(P_i\). By \eqref{eq:projection},
\[
 E^+(-\alpha,z)C_i(t)
 =\frac{F_i(t,z)H_i(t)}{P_i(F_i(t,z)H_i(t))}
 =C_i(t).
\]
Since the substitutions preserve products, Lemma~\ref{lem:center-invariants} gives \(k[c_{i,n}\mid q_i\nmid n]\subseteq Z\).

Conversely, let \(b\in M(1)_k\) be fixed by all the substitutions. Fix \(i\) and put \(u=t^{q_i}\). Let \(A_i\) be the polynomial algebra generated by the entire family of coefficients \(c_{j,n}\) together with the coefficients of \(H_{j,0}\) for \(j\ne i\). In the coordinates introduced above,
\[
 M(1)_k=A_i[h_{jq_i}(e_i)\mid j\ge1].
\]
Choose \(N\ge1\) such that \(b\) involves only the first \(N\) coefficients of positive degree in \(H_{i,0}(u)\). For a series \(K(u)\) with constant term \(1\), write \(b(K)\) for the result of replacing \(h_{jq_i}(e_i)\) by \([u^j]K(u)\) for \(1\le j\le N\), keeping \(A_i\) fixed. The substitution \(E^+(-f_i,z)\) fixes \(A_i\) and sends
\[
 H_{i,0}(u)\longmapsto (1-z^{-q_i}u)^{r_i}H_{i,0}(u),
 \qquad r_i=\frac{d_i}{q_i}=u_i\in\ZZ_{>0},\quad p\nmid r_i.
\]
The map \(M(1)_k[\lambda]\to M(1)_k[z^{-1}]\) sending \(\lambda\) to \(z^{-q_i}\) is injective. Thus the invariance of \(b\) gives the polynomial identity
\[
 b\bigl((1-\lambda u)^{r_i}H_{i,0}(u)\bigr)=b(H_{i,0}(u))
 \qquad\text{in }M(1)_k[\lambda].
\]
Extend the coefficient ring to \(M(1)_k[\lambda_1,\ldots,\lambda_N]\). For each \(\nu\), the substitution with \(\lambda=\lambda_\nu\) fixes \(A_i\) and all the parameters. By the identity above it also fixes \(b\). Composing the \(N\) substitutions multiplies \(H_{i,0}(u)\) by the product on the left below. Write
\[
 \left(\prod\limits_{\nu=1}^N(1-\lambda_\nu u)\right)^{r_i}
 \equiv 1+\sum\limits_{j=1}^N \beta_j u^j\pmod{u^{N+1}},
 \qquad P_N(u)=1+\sum\limits_{j=1}^N X_j u^j.
\]
Here \(\beta_j\) is the coefficient of \(u^j\) in the product on the left.
By invariance, the polynomial
\[
 b(P_N H_{i,0})-b(H_{i,0})\in M(1)_k[X_1,\ldots,X_N]
\]
vanishes after the substitution \(X_j=\beta_j\). Since \(p\nmid r_i\), Lemma~\ref{lem:parameters} with \(A=M(1)_k\) shows that this polynomial is zero. We may therefore specialize the \(X_j\) so that
\[
 P_N(u)\equiv H_{i,0}(u)^{-1}\pmod{u^{N+1}}.
\]
It follows that \(b=b(H_{i,0})=b(1)\in A_i\). Repeating the argument for every \(i\) gives
\[
 b\in\bigcap_{i=1}^d A_i
 =k[c_{j,n}\mid 1\le j\le d,\ q_j\nmid n],
\]
where the equality follows from the algebraic independence of the coordinates
\(c_{j,n}\) and \(h_{mq_j}(e_j)\) established by the triangular change of variables above. In particular, the \(c_{j,n}\) are algebraically independent, completing the asserted polynomial description of \(Z\).

\smallskip
\noindent\textit{(ii) Action of the center on the \(L\)-homogeneous subspaces.}
Fix \(\gamma\in L\). For \(P=\prod\limits_{a=1}^l H_{\mu_a}(w_a)\) as in Lemma~\ref{lem:osc}, write \(\Phi=\Phi_{\gamma,P}\). Put \(B=M(1)_k((z))[[w_1,\ldots,w_l]]\). Since \((e_i,\gamma)\) and all \((e_i,\mu_a)\) belong to \(q_i\ZZ\), the last two factors in the formula for \(\Phi(H_i(t))\) have product \(G_i(t)\) satisfying
\[
 \Phi(H_i(t))=\frac{H_i(z+t)}{H_i(z)}G_i(t),
 \qquad G_i(t)\in 1+t^{q_i}B[[t^{q_i}]].
\]
Indeed, \((1+x)^{q_i r}=(1+x^{q_i})^r\) for \(r\in\ZZ\) and \((z+t)^{q_i}=z^{q_i}+t^{q_i}\). Since \(\Phi\) acts on coefficients, it commutes with \(P_i\). Applying \eqref{eq:projection} to the unit \(\frac{G_i(t)}{H_i(z)}\) gives
\[
 \Phi(C_i(t))
 =\frac{\Phi(H_i(t))}{P_i(\Phi(H_i(t)))}
 =\frac{H_i(z+t)}{P_i(H_i(z+t))}.
\]
In \(\Phi(H_i(t))\), all dependence on \(P\) and \(\gamma\) occurs in \(G_i(t)\). This factor cancels in the quotient, so we may take \(P=1\) and \(\gamma=0\) to identify the right side with \(D(z)C_i(t)\). By (i), every \(c\in Z\) is a polynomial in the coefficients of the \(C_i(t)\). Both \(\Phi_{\gamma,P}\) and \(\Phi_{0,1}\) are algebra homomorphisms, so
\[
 \Phi_{\gamma,P}(c)=\Phi_{0,1}(c)=D(z)c.
\]
Lemma~\ref{lem:osc} now gives \(Y(c,z)(P e^\gamma)=(D(z)c)P e^\gamma\). As \(P\) varies, the coefficients of the series \(P e^\gamma\) in the \(w_a\) span \(M(1)_k e^\gamma\). Comparing coefficients proves (ii), with the \((-1)\)-product obtained by taking the constant term in \(z\).

\smallskip
\noindent\textit{(iii) Translation operators on the center.}
By the Frobenius identity,
\[
 H_i(t+z)=C_i(t+z)H_{i,0}(t^{q_i}+z^{q_i}).
\]
The second factor is a unit in \(M(1)_k[[z]][[t^{q_i}]]\). By \eqref{eq:projection},
\[
 P_i(H_i(t+z))
 =H_{i,0}(t^{q_i}+z^{q_i})P_i(C_i(t+z)).
\]
Cancelling this unit in the quotient obtained in the proof of (ii) gives
\[
 D(z)C_i(t)
 =\frac{H_i(t+z)}{P_i(H_i(t+z))}
 =\frac{C_i(t+z)}{P_i(C_i(t+z))}.
\]
The denominator on the right has constant term \(C_i(z)\) in \(t\), a unit in \(Z[[z]]\).
\end{proof}

For \(m\ge0\), put \(Z_m:=\{c\in Z\mid c\text{ is homogeneous of weight }m\}\). Thus \(Z=\bigoplus_{m\ge0}Z_m\) and \(Z_+=\bigoplus_{m\ge1}Z_m\).
\begin{corollary}\label{cor:hasse}
Under multiplication and the translation operators, \(Z\) is generated by the \(c_{i,p^j}\) with \(0\le j<s_i\). This generating set is minimal. The minimum number of generators is \(\sum\limits_i s_i=v_p(\det L)\).
\end{corollary}

\begin{proof}
Modulo \(Z_+^2\), Theorem~\ref{thm:center}\textup{(iii)} gives
\[
 D(z)C_i(t)
 \equiv
 1+\sum_{\substack{m\ge1\\q_i\nmid m}}
 c_{i,m}\bigl((t+z)^m-P_i((t+z)^m)\bigr)
 \pmod{Z_+^2}.
\]
Comparing the coefficients of \(t^nz^a\), for \(a\ge0\) and \(q_i\nmid n\), yields
\begin{equation}\label{eq:hasse-linear}
 D^{(a)}c_{i,n}
 \equiv
 \binom{n+a}{n}c_{i,n+a}
 \pmod{Z_+^2}.
\end{equation}
Here \(c_{i,n+a}=0\) if \(q_i\mid n+a\). If \(q_i\nmid n\), write \(j=\ord(n)\) and \(n=p^jm\) with \(p\nmid m\). Then \(0\le j<s_i\) and \(\binom{n}{p^j}\equiv m=n/p^j\not\equiv0\pmod p\).
Taking \(a=n-p^j\) in \eqref{eq:hasse-linear}, we obtain
\begin{equation}\label{eq:hasse-reduction}
 c_{i,n}
 \equiv
 \left(\frac{n}{p^j}\right)^{-1}
 D^{(n-p^j)}c_{i,p^j}
 \pmod{Z_+^2}.
\end{equation}
Here the inverse is taken in \(k\). Since every factor in a decomposable term of weight \(n\) has weight strictly between \(0\) and \(n\), induction on \(n\) gives generation of \(Z\).

For minimality, consider the quotient
\[
 \frac{Z_+}{Z_+^2+\sum\limits_{a>0}D^{(a)}Z_+}.
\]
By \eqref{eq:hasse-reduction}, the classes of the \(c_{i,p^j}\), \(0\le j<s_i\), span this quotient. They are linearly independent: for \(0<r<p^j\), \eqref{eq:hasse-linear} gives \(D^{(p^j-r)}c_{i,r}\equiv\binom{p^j}{r}c_{i,p^j}=0\pmod{Z_+^2}\), while the linear terms in the translation formula involve only coefficients with the same first index. Every generating set, after subtraction of constant terms, spans this quotient. Since \(d_i=q_i u_i\) with \(p\nmid u_i\) and \(\det L=\prod_i d_i\) up to sign, we obtain
\[
 \dim_k\frac{Z_+}{Z_+^2+\sum\limits_{a>0}D^{(a)}Z_+}
 =\sum\limits_i s_i
 =\sum\limits_i v_p(d_i)
 =v_p(\det L).
\]
This proves the minimality and the stated number of generators.
\end{proof}

For a rank-one lattice \(L=\ZZ\alpha\) with \((\alpha,\alpha)=2p^s\), where \(s\ge0\), we have \(q=p^s\), and Theorem~\ref{thm:center}\textup{(i)} gives \(Z=k[c_n\mid n\ge1,\ p^s\nmid n]\).

\section{Ideals and the center}

A subspace \(I\subseteq V\) is an ideal if \(a_nb,b_na\in I\) for all \(a\in V\), \(b\in I\) and \(n\in\ZZ\). Since \(D^{(r)}b=b_{-r-1}\one\) and \(Y(b,z)a=D(z)Y(a,-z)b\), this is equivalent to
\[
 a_nI\subseteq I,\qquad D^{(r)}I\subseteq I
 \qquad(a\in V,\ n\in\ZZ,\ r\geq0).
\]
We impose no grading condition. For a subspace \(\mathfrak a\subseteq Z\), put \(\mathfrak a_{-1}V:=\operatorname{span}_k\{c_{-1}v\mid c\in\mathfrak a,\ v\in V\}\).

We distinguish the homogeneous components \(V^\gamma=M(1)_k e^\gamma\) of the \(L\)-grading from the weight spaces \(V_n\). For homogeneous \(b\in M(1)_k\) we have
\[
 \wt h_j(e_i)=j,\qquad
 \wt(b e^\gamma)=\wt b+\frac{(\gamma,\gamma)}{2},\qquad
 V=\bigoplus\limits_{n\ge0}V_n.
\]
A graded ideal means an ideal \(I=\bigoplus\limits_{n\ge0}(I\cap V_n)\). The grading on \(Z\) is the induced weight grading.

As in Griess and Lam~\citep{GL}, put \(M_k=k[h_{nq_i}(e_i)\mid 1\le i\le d,\ n\ge1]\). By the triangular change of variables in Section~\ref{sec:center} and Theorem~\ref{thm:center}\textup{(i)}, multiplication induces a \(k\)-algebra isomorphism \(Z\otimes_k M_k\cong M(1)_k\). If \(\mathfrak a\) is an ideal of \(Z\) satisfying \(D^{(r)}\mathfrak a\subseteq\mathfrak a\) for all \(r\ge0\), then \(\mathfrak a_{-1}V\) is an ideal by commutation of the central modes with all modes and the product rule for \(D(z)\). Put \(A=Z/\mathfrak a\). Under the above identification, Theorem~\ref{thm:center}\textup{(ii)} gives the vector space decompositions
\begin{align}
 \mathfrak a_{-1}V
 &=\bigoplus_{\gamma\in L}(\mathfrak a\otimes_k M_k)e^\gamma,\notag\\
 V/\mathfrak a_{-1}V
 &\cong\bigoplus_{\gamma\in L}(A\otimes_k M_k)e^\gamma.\label{eq:coeff}
\end{align}
In particular, \((\mathfrak a_{-1}V)\cap Z=\mathfrak a\). In this quotient \eqref{eq:exp} still holds, since every \(E^+(-\alpha,z)\) fixes \(Z\). We grade \(A\otimes_k M_k\) by assigning degree zero to \(A\) and degree \(nq_i\) to \(h_{nq_i}(e_i)\).

\begin{lemma}\label{lem:separate}
Let \(\beta\in L^*\). Suppose that \eqref{eq:exp} holds on
\[
 \bigoplus_{\gamma\in\beta+L}(A\otimes_k M_k)e^\gamma
\]
with cocycle factor \(\epsilon(\alpha,\gamma-\beta)\) for \(\alpha\in L\) and \(\gamma\in\beta+L\). If \(W\) is a nonzero \(k\)-subspace of this direct sum satisfying
\[
 (e^\alpha)_n W\subseteq W
 \qquad(\alpha\in L,\ n\in\ZZ),
\]
then \(a e^\eta\in W\) for some \(0\ne a\in A\) and \(\eta\in\beta+L\).
\end{lemma}
\begin{proof}
Take \(0\ne w=\sum_{\gamma\in F}b_\gamma e^\gamma\in W\), where \(F\) is the support of \(w\). By avoiding finitely many proper hyperplanes in \(\QQ\otimes_{\ZZ}L\) and clearing denominators, we can choose \(\alpha\in L\) such that the integers \((\alpha,\gamma)\), \(\gamma\in F\), are pairwise distinct. Choose \(M\ge1\) such that \(p^M>\max_{\gamma\in F}\deg b_\gamma\). By \eqref{eq:shiftH} and the Frobenius identity,
\[
\begin{aligned}
 E^+(-p^M\alpha,z)H_i(t)
 &=\left(1-\frac{t^{p^M}}{z^{p^M}}\right)^{(\alpha,e_i)}H_i(t)\\
 &\equiv H_i(t)\pmod{t^{p^M}}.
\end{aligned}
\]
Since the substitution fixes \(A\), it follows that \(E^+(-p^M\alpha,z)b_\gamma=b_\gamma\) for every \(\gamma\in F\). Choose \(\gamma_0\in F\) such that \((\alpha,\gamma_0)=\min\limits_{\gamma\in F}(\alpha,\gamma)\), and put \(m=p^M(\alpha,\gamma_0)\). Since \(H_{p^M\alpha}(0)=1\), taking the coefficient of the lowest power of \(z\) in \eqref{eq:exp} gives
\[
 (e^{p^M\alpha})_{-m-1}w
 =\pm b_{\gamma_0}e^{p^M\alpha+\gamma_0}\in W.
\]
Thus \(W\) contains a nonzero vector \(be^\eta\) with \(\eta\in\beta+L\).

The common invariants of the \(E^+(-f_i,z)\) in \(A\otimes_k M_k\) are precisely \(A\). Indeed, these substitutions fix \(A\), and the argument in the proof of Theorem~\ref{thm:center}\textup{(i)} applies with \(A\otimes_k M_k\) as the coefficient ring in Lemma~\ref{lem:parameters}. Substituting the truncated inverse of each \(H_{i,0}\) removes all variables of \(M_k\), even when \(A\) has zero divisors. Among all nonzero vectors \(be^\eta\in W\) with \(\eta\in\beta+L\), choose one with \(\deg b\) minimal, where \(\deg b\) denotes the largest degree occurring in \(b\). If \(b\notin A\), choose \(i\) such that
\[
 E^+(-f_i,z)b=\sum_{\ell=0}^N b_\ell z^{-\ell},
 \qquad N>0,\quad b_N\ne0.
\]
Assign degree \(1\) to \(z^{-1}\). Comparing coefficients of \(u^j\) in
\[
 E^+(-f_i,z)H_{i,0}(u)
 =(1-uz^{-q_i})^{d_i/q_i}H_{i,0}(u)
\]
shows that the substitution preserves the grading, since it fixes the other generators of \(M_k\). Hence \(\deg b_N\le\deg b-N<\deg b\). Taking the coefficient of the lowest power of \(z\) in \eqref{eq:exp} gives
\[
 (e^{f_i})_{N-(f_i,\eta)-1}(be^\eta)
 =\pm b_Ne^{\eta+f_i}\in W,
\]
contradicting the minimality of \(\deg b\). Thus \(b\in A\), as required.
\end{proof}

\begin{theorem}\label{thm:ideals}
The maps
\[
 I\longmapsto I\cap Z,\qquad \mathfrak a\longmapsto \mathfrak a_{-1}V
\]
are mutually inverse isomorphisms between the lattice of ideals of \(V\) and the lattice of ideals of \(Z\) stable under all translation operators. They restrict to a correspondence between graded ideals.
\end{theorem}
\begin{proof}
As shown above, \(\mathfrak a_{-1}V\) is an ideal for every ideal \(\mathfrak a\) of \(Z\) stable under all translation operators, and \eqref{eq:coeff} gives \((\mathfrak a_{-1}V)\cap Z=\mathfrak a\).

Conversely, let \(I\) be an ideal of \(V\) and put \(\mathfrak a=I\cap Z\). Then \(\mathfrak a\) is stable under all translation operators and \(\mathfrak a_{-1}V\subseteq I\). Let \(\pi:V\to V/\mathfrak a_{-1}V\) be the quotient map. Since \(\ker\pi\subseteq I\), we have
\[
 \pi(I)\cap A=\pi(I)\cap\pi(Z)=\pi(I\cap Z)=0.
\]
If \(\pi(I)\ne0\), Lemma~\ref{lem:separate} gives \(a e^\eta\in\pi(I)\) for some \(0\ne a\in A\) and \(\eta\in L\). The lowest coefficient of \(Y(e^{-\eta},z)a e^\eta\) is \(\pm a\), contradicting \(\pi(I)\cap A=0\). Thus \(I=\mathfrak a_{-1}V\). Both maps preserve inclusion and take graded ideals to graded ideals.
\end{proof}

By Theorem~\ref{thm:ideals}, every ideal \(I\) of \(V\) satisfies
\[
 I=(I\cap Z)_{-1}V
 =\bigoplus_{\gamma\in L}\bigl((I\cap Z)\otimes_k M_k\bigr)e^\gamma.
\]
In particular, every ideal of \(V\) is \(L\)-graded.

\begin{corollary}\label{cor:quotcenter}
For every ideal \(I\) of \(V\), the quotient map \(V\to V/I\) induces an isomorphism
\[
 Z/(I\cap Z)\cong Z(V/I).
\]
The ideal \((Z_+)_{-1}V\) is maximal and is the unique maximal graded ideal of \(V\).
\end{corollary}
\begin{proof}
Let \(\pi:V\to V/I\) be the quotient map, and put \(\mathfrak a=I\cap Z\), \(A=Z/\mathfrak a\), and \(B=A\otimes_k M_k\). By Theorem~\ref{thm:ideals} and \eqref{eq:coeff}, \(I=\mathfrak a_{-1}V\) and \(V/I=\bigoplus_{\gamma\in L}Be^\gamma\). Take \(v=\sum_\delta b_\delta e^\delta\in Z(V/I)\). Suppose \(b_\gamma\ne0\) for some \(\gamma\ne0\). Write \(E^+(\gamma,z)b_\gamma=\sum_{j=0}^N u_jz^{-j}\) with \(u_N\ne0\), which is possible since \(u_0=b_\gamma\). Only the summand \(b_\gamma e^\gamma\) contributes to the component of \(L\)-degree zero in \(Y(e^{-\gamma},z)v\). By \eqref{eq:exp}, this component is
\[
 \epsilon(-\gamma,\gamma)\,z^{-(\gamma,\gamma)}
 H_{-\gamma}(z)\Bigl(\sum_{j=0}^N u_jz^{-j}\Bigr)e^0.
\]
Since \(H_{-\gamma}(0)=1\), its lowest exponent is \(-(\gamma,\gamma)-N<0\), with nonzero coefficient \(\pm u_Ne^0\). This contradicts \(Y(e^{-\gamma},z)v\in(V/I)[[z]]\). Thus \(v=be^0\) for some \(b\in B\). For each \(i\), regularity of \(Y(e^{f_i},z)v\) gives
\[
 H_{f_i}(z)E^+(-f_i,z)b\in B[[z]]
 \quad\Longrightarrow\quad
 E^+(-f_i,z)b\in B[[z]]\cap B[z^{-1}]=B,
\]
because \(H_{f_i}(0)=1\). The constant term is \(b\), so \(E^+(-f_i,z)b=b\) for every \(i\). By the proof of Lemma~\ref{lem:separate}, \(b\in A\). Hence \(Z(V/I)\subseteq Ae^0=\pi(Z)\). The reverse inclusion follows from \(\pi(x)_n\pi(c)=\pi(x_nc)=0\) for \(x\in V\), \(c\in Z\), and \(n\ge0\). Since \(\ker(\pi|_Z)=I\cap Z\), the quotient map induces the asserted isomorphism.

Since \(D^{(r)}Z_n\subseteq Z_{n+r}\), the ideal \(Z_+\) is stable under all translation operators. As \(Z/Z_+\cong k\), \(Z_+\) is maximal in \(Z\), and Theorem~\ref{thm:ideals} gives the maximality of \((Z_+)_{-1}V\) in \(V\). Finally, let \(J\) be a proper graded ideal of \(V\). Then \(J\cap Z\) is a proper graded ideal of \(Z\). Since \(Z_0=k\one\), it follows that \(J\cap Z\subseteq Z_+\). Thus \(J=(J\cap Z)_{-1}V\subseteq(Z_+)_{-1}V\). As \((Z_+)_{-1}V\) is itself graded by Theorem~\ref{thm:ideals}, it is the unique maximal graded ideal.
\end{proof}

\begin{theorem}\label{thm:ungraded}
If \(p\mid\det L\), then \(V\) has infinitely many maximal ideals that are not graded.
\end{theorem}
\begin{proof}
Fix \(i\) with \(q_i\ge p\) and write \(q=q_i\), \(C(t)=C_i(t)\) and \(c_n=c_{i,n}\). Let \(\overline{k}\) be an algebraic closure of \(k\). For \(\lambda\in\overline{k}^{\,\times}\), put
\[
 G(t)=1+\sum_{r\ge0}\lambda^{p^r}t^{(p-1)p^r}
 \in k(\lambda)[[t]].
\]
By the Frobenius identity, \(G(t)-G(t)^p=\lambda t^{p-1}\). Define a \(k\)-algebra homomorphism \(\chi_\lambda:Z\to k(\lambda)\) by specifying its values on the coefficients of the series \(C_j(t)\):
\[
 \chi_\lambda(C_j(t))=1\quad(j\ne i),\qquad
 \chi_\lambda(C(t))=\frac{G(t)}{G(t)^p}
 =1+\frac{\lambda t^{p-1}}{G(t)^p}.
\]
Since \(G(t)^{-p}\in k(\lambda)[[t^p]]\), every positive exponent in the last series is congruent to \(p-1\) modulo \(p\) and hence is not divisible by \(q\). Thus \(\chi_\lambda\) is well defined by Theorem~\ref{thm:center}\textup{(i)}. Let
\[
\begin{aligned}
 \Phi_\lambda:Z&\longrightarrow k(\lambda)[[z]],\\
 c&\longmapsto\chi_\lambda(D(z)c)
 =\sum_{r\ge0}\chi_\lambda(D^{(r)}c)z^r,
\end{aligned}
\]
and put \(A_\lambda=\Phi_\lambda(Z)\).

For \(f(z)\in k(\lambda)[[z]]\), define the Hasse derivatives by \(\partial_z^{(r)}f(z)=[w^r]f(z+w)\). Since \(D(z)D(w)=D(z+w)\), we have
\[
\begin{aligned}
 \Phi_\lambda(D(w)c)
 &=\chi_\lambda(D(z)D(w)c)\\
 &=\chi_\lambda(D(z+w)c)\\
 &=\left.\Phi_\lambda(c)\right|_{z\mapsto z+w}.
\end{aligned}
\]
Comparing coefficients of \(w^r\) gives
\[
 \Phi_\lambda(D^{(r)}c)=\partial_z^{(r)}\Phi_\lambda(c)
 \qquad(c\in Z,\ r\ge0).
\]
Hence \(\ker\Phi_\lambda\) is stable under all translation operators, and \(A_\lambda\) is stable under all Hasse derivatives.

We first show that \(z\in A_\lambda\). Since \(q\ge p\), we have \(P_i(\chi_\lambda(C(t+z)))\equiv\chi_\lambda(C(z))\pmod{t^p}\). By Theorem~\ref{thm:center}\textup{(iii)} and \(G(t+z)^p\equiv G(z)^p\pmod{t^p}\), we obtain
\[
\begin{aligned}
 \Phi_\lambda(C(t))
 &\equiv\frac{\chi_\lambda(C(t+z))}{\chi_\lambda(C(z))}\\
 &\equiv\frac{G(t+z)}{G(z)}\\
 &\equiv 1+\frac{\lambda((t+z)^{p-1}-z^{p-1})}{G(z)}
 \pmod{t^p}.
\end{aligned}
\]
Comparing coefficients gives
\[
 \Phi_\lambda(c_j)=\binom{p-1}{j}\frac{\lambda z^{p-1-j}}{G(z)}
 \qquad(1\le j\le p-1).
\]
In particular, \(H:=\Phi_\lambda(c_{p-1})=\lambda/G(z)\) and \(K:=\Phi_\lambda(c_{p-2})=-zH\). Since \(p\) is odd and \(G(z)-G(z)^p=\lambda z^{p-1}\),
\[
\begin{aligned}
 H^{p-1}-K^{p-1}H
 &=H^{p-1}-z^{p-1}H^p\\
 &=\lambda^{p-1}\frac{G(z)-\lambda z^{p-1}}{G(z)^p}\\
 &=\lambda^{p-1}.
\end{aligned}
\]
Put \(b=\lambda^{p-1}\in A_\lambda\). Since \(b\ne0\) is algebraic over \(k\), we have \(b^{-1}\in k[b]=k(b)\subseteq A_\lambda\). Thus \(H^{-1}=b^{-1}(H^{p-2}-K^{p-1})\in A_\lambda\), and hence \(z=-KH^{-1}\in A_\lambda\).

Next, put \(F=k(\lambda)(z,G(z))\subseteq k(\lambda)((z))\). We show that \(A_\lambda\subseteq F\). Since
\[
 (t+z)^{(p-1)p^r}
 =\sum_{a=0}^{p-1}\binom{p-1}{a}t^{ap^r}z^{(p-1-a)p^r},
\]
only finitely many \(r\) contribute to the coefficient of \(t^j\) in \(G(t+z)\) for each \(j>0\). Thus \(G(t+z)\in G(z)+t\,k(\lambda)[z][[t]]\). In particular, \(\chi_\lambda(C(t+z))=G(t+z)^{1-p}\) and its projection under \(P_i\) have coefficients in \(F\) and common constant term \(G(z)^{1-p}\ne0\). By Theorem~\ref{thm:center}\textup{(iii)},
\[
 \Phi_\lambda(C(t))
 =\frac{\chi_\lambda(C(t+z))}
 {P_i(\chi_\lambda(C(t+z)))}
 \in F[[t]].
\]
Since \(\Phi_\lambda(C_j(t))=1\) for \(j\ne i\), Theorem~\ref{thm:center}\textup{(i)} gives \(A_\lambda\subseteq F\). Finally, \(\lambda\) is algebraic over \(k\) and \(G(z)^p-G(z)+\lambda z^{p-1}=0\). Hence \([F:k(z)]\le p[k(\lambda):k]<\infty\), so every element of \(A_\lambda\) is algebraic over \(k(z)\).

Let \(I\) be a nonzero ideal of \(A_\lambda\) stable under all Hasse derivatives and take \(0\ne f\in I\). Since \(f\ne0\), its minimal polynomial over \(k(z)\) has nonzero constant term. Clearing denominators gives
\[
 a_0(z)+a_1(z)f+\cdots+a_\ell(z)f^\ell=0,\qquad
 a_j(z)\in k[z],\quad a_0(z)\ne0.
\]
Since \(k[z]\subseteq A_\lambda\), we have
\[
 0\ne a_0(z)=-f\sum_{j=1}^{\ell}a_j(z)f^{j-1}\in I\cap k[z].
\]
For \(r=\deg a_0\), it follows that \(\partial_z^{(r)}a_0(z)=[z^r]a_0(z)\in I\cap k^\times\). Thus \(I=A_\lambda\). Since the isomorphism \(Z/\ker\Phi_\lambda\cong A_\lambda\) intertwines the translation operators with the Hasse derivatives, \(\ker\Phi_\lambda\) is maximal among the proper ideals of \(Z\) stable under all translation operators. By Theorem~\ref{thm:ideals}, \(\mathfrak m_\lambda=(\ker\Phi_\lambda)_{-1}V\) is therefore a maximal ideal of \(V\) over \(k\).

Finally, put
\[
 c_*=c_{p-1}^{p-1}-c_{p-2}^{p-1}c_{p-1}\in Z_{(p-1)^2}.
\]
Then \(\Phi_\lambda(c_*)=H^{p-1}-K^{p-1}H=b\). Since \(Z\) is a domain and \(c_*\) is nonzero of positive weight, its powers are linearly independent. Let \(m_b\) be the minimal polynomial of \(b\) over \(k\). Since \(\mathfrak m_\lambda\cap Z=\ker\Phi_\lambda\), restricting \(\Phi_\lambda\) to \(k[c_*]\) gives
\[
 \mathfrak m_\lambda\cap k[c_*]=m_b(c_*)k[c_*].
\]
The component of weight zero of \(m_b(c_*)\) is \(m_b(0)\one\ne0\), since \(b\ne0\). If \(\mathfrak m_\lambda\) were graded, it would contain \(\one\), so \(\mathfrak m_\lambda=V\), a contradiction. Moreover, distinct monic minimal polynomials give distinct intersections with \(k[c_*]\), and hence distinct maximal ideals of \(V\). As \(\lambda\) ranges over \(\overline{k}^{\,\times}\), so does \(b=\lambda^{p-1}\). Since \(\overline{k}^{\,\times}\) is infinite and each nonzero polynomial has only finitely many roots, infinitely many distinct minimal polynomials occur. This proves the theorem.
\end{proof}

\section{Integral lifts in Witt coordinates}

We restrict the symmetric invariant form of the rational lattice vertex algebra to \(V_R\), with \(\langle\one,\one\rangle=1\). Invariance means that
\[
 \langle Y(a,z)u,v\rangle
 =\langle u,Y(e^{zL(1)}(-z^{-2})^{L(0)}a,z^{-1})v\rangle .
\]
Since \(L(1)e^\gamma=0\), pairing \(Y(e^\gamma,z)\one\) with \(e^{-\gamma}\) and comparing constant terms gives
\[
 \langle e^\gamma,e^{-\gamma}\rangle
 =(-1)^{\frac{(\gamma,\gamma)}{2}}\epsilon(\gamma,-\gamma)=1
\]
by our choice of cocycle. The following calculation shows that the form takes values in \(R\). For \(a\ge0\) put
\begin{equation}\label{eq:J}
 J^a=\operatorname{im}\bigl(\{v\in V_R\mid \langle v,V_R\rangle\subseteq p^aR\}\longrightarrow V\bigr).
\end{equation}
Then \(J^0=V\), and \(J^1\) is the radical of the reduced form. If all \(s_i=0\), the pairing is nondegenerate modulo \(p\) and \(J^a=0\) for every \(a\ge1\).

Since \(L(0)\mu(-1)\one=\mu(-1)\one\) and \(L(1)\mu(-1)\one=0\), invariance gives
\[
 \langle\mu(n)u,v\rangle=-\langle u,\mu(-n)v\rangle
 \qquad(n\in\ZZ).
\]
For \(b,c\in M(1)_R\) and \(\gamma,\delta\in L\), taking \(n=0\) gives
\((\mu,\gamma+\delta)\langle be^\gamma,ce^\delta\rangle=0\) for all \(\mu\in L\).
Thus \(\langle be^\gamma,ce^\delta\rangle=0\) unless \(\gamma+\delta=0\).
Using \([e_i(n),f_j(-m)]=nd_i\delta_{ij}\delta_{nm}\) for \(m,n\ge1\) to commute the positive modes past the negative modes, we obtain (see also \citep{GL})
\[
 \left\langle\prod\limits_{a=1}^A H_{e_i}(t_a),\,
              \prod\limits_{b=1}^B H_{f_j}(u_b)\right\rangle
 =\prod\limits_{a=1}^A\prod\limits_{b=1}^B(1-t_a u_b)^{d_i\delta_{ij}}.
\]
Identify the two copies of \(M(1)_R\) with \(\Lambda_R^{\otimes d}\), where \(\Lambda_R\) is the ring of symmetric functions over \(R\), using \(H_{e_i}\) on the left and \(H_{f_i}\) on the right. Write \((\, ,\, )_{\rm H}\) for the tensor product of the Hall pairings. In each factor, the Cauchy identity and the orthonormality of the Schur functions give
\[
 \left(f,\prod_{b=1}^B H(u_b)\right)_{\rm H}=f(u_1,\ldots,u_B)
 \qquad(f\in\Lambda_R),
\]
where \(H(t)\) is the generating series of complete symmetric functions. For \(r\in\ZZ\), write \([r]\) for the \(R\)-algebra endomorphism of \(\Lambda_R\) defined by \([r]H(t)=H(t)^r\) (see \citep{Hazewinkel}). In the left coordinates put
\[
 \mathcal T=\bigotimes_{i=1}^d[-d_i],\qquad
 \mathcal T H_{e_i}(t)=H_{e_i}(t)^{-d_i}.
\]
Under specialization to \(u_1,\ldots,u_B\), \(H(t)^{-d_i}\) becomes \(\prod_{b=1}^B(1-tu_b)^{d_i}\). Comparing coefficients in each factor and using \(\langle e^\gamma,e^{-\gamma}\rangle=1\), we obtain
\(\langle be^\gamma,ce^\delta\rangle=\delta_{\gamma+\delta,0}(\mathcal T b,c)_{\rm H}\).
Since the Schur basis is orthonormal for the Hall pairing, the form is \(R\)-valued and
\[
 \langle be^\gamma,V_R\rangle\subseteq p^aR
 \quad\Longleftrightarrow\quad
 \mathcal T b\in p^a M(1)_R.
\]

For each \(i\), we use the \(p\)-typical decomposition of the big Witt vectors over \(R\)-algebras \citep{Hazewinkel}. Define the \(p\)-typical Witt coordinates \(x_{i,m,j}\) by the Artin--Hasse factorization
\[
 H_i(t)=\prod_{\substack{m\ge1\\p\nmid m}}\prod_{j\ge0}
 E_p(x_{i,m,j}t^{mp^j}),\qquad
 E_p(t)=\exp\!\left(\sum_{k\ge0}\frac{t^{p^k}}{p^k}\right).
\]
The Artin--Hasse exponential \(E_p(t)\) belongs to \(1+tR[[t]]\) \citep{Robert}. Since \([t]E_p(t)=1\), comparing coefficients of \(t^n\) for \(n=mp^j\), \(p\nmid m\), gives
\[
 h_n(e_i)-x_{i,m,j}\in
 R[x_{i,m',j'}\mid m'p^{j'}<n].
\]
Thus, in order of increasing weight, each \(h_n(e_i)\) is the sum of \(x_{i,m,j}\), where \(n=mp^j\), and a polynomial over \(R\) in the coordinates of smaller weight. In particular, \(x_{i,m,j}\) has weight \(mp^j\). Fix \(i,m\) and write \(x_j=x_{i,m,j}\). Taking logarithms over \(\QQ\) gives
\[
 p^j[t^{mp^j}]\log H_i(t)
 =\sum_{\ell=0}^j p^\ell x_\ell^{p^{j-\ell}}=w_j,
\]
where \(w_j\) is the \(j\)th Witt polynomial. The values of these polynomials are called the ghost components, with respect to which Witt addition and multiplication are componentwise. For \(r\in\ZZ\), raising \(H_i(t)\) to the \(r\)th power therefore induces multiplication by \(r\) on the additive group of each \(p\)-typical Witt ring, with \([r](w_j)=rw_j\). Solving these identities successively over \(\QQ\) and using the fact that \([r]\) preserves the polynomial ring over \(R\) in all the Witt coordinates, we obtain
\[
 [r](x_0)=rx_0,\qquad
 [r](x_j)-rx_j\in R[x_0,\ldots,x_{j-1}]\quad(j\ge1).
\]
Since \(d_i=p^{s_i}u_i\), we have
\[
 [-d_i]=[-1]\circ[u_i]\circ[p^{s_i}].
\]
The first two maps are graded automorphisms over \(R\) because their diagonal entries are units. It therefore suffices to study \([p^s]\) on a single \(p\)-typical factor \(R[x_0,x_1,\ldots]\).

After reduction modulo \(p\), put
\[
 H_i^{<s_i}(t)=\prod_{\substack{m\ge1\\p\nmid m}}\prod_{0\le j<s_i}
 E_p(x_{i,m,j}t^{mp^j}).
\]
Since \(H_i(t)/H_i^{<s_i}(t)\) is a unit in \(M(1)_k[[t^{q_i}]]\), the projection formula~\eqref{eq:projection} gives \(C_i(t)=H_i^{<s_i}(t)/P_i(H_i^{<s_i}(t))\). For \(q_i\nmid n\), write \(n=mp^j\) with \(p\nmid m\), so that \(j<s_i\). Comparing coefficients of \(t^n\) in \(H_i^{<s_i}(t)=C_i(t)P_i(H_i^{<s_i}(t))\) gives
\[
 c_{i,n}-x_{i,m,j}\in
 k[x_{i,m',j'}\mid m'p^{j'}<n,\ 0\le j'<s_i],
\]
since only terms of degree strictly less than \(n\) in \(P_i(H_i^{<s_i}(t))\) contribute. By Theorem~\ref{thm:center}\textup{(i)} and the preceding triangular relations, we obtain
\[
 Z=k[x_{i,m,j}\mid 1\le i\le d,\ m\ge1,\ p\nmid m,\ 0\le j<s_i].
\]

Fix \(i,m\), put \(s=s_i\ge1\), and suppress \(i,m\) from the notation. Let \(F\) be the endomorphism of \(R[x_0,x_1,\ldots]\) induced by the Witt Frobenius. On the ghost components \(w_j\) and the Witt coordinates \(x_j\) we have \citep{Hazewinkel}
\[
 F(w_j)=w_{j+1},\qquad F(x_j)\equiv x_j^p\pmod p.
\]
For \(0\le j<s\), put \(g_{j,0}=x_j\) and \(A_{j,0}=s-j\), and define recursively for \(r\ge0\)
\begin{equation}\label{eq:recur}
 g_{j,r+1}=p^{(p-1)A_{j,r}}F(g_{j,r})-g_{j,r}^p,\qquad
 A_{j,r+1}=pA_{j,r}+1 .
\end{equation}
Since \(p\) is odd and \(A_{j,r}\ge1\), induction gives
\[
 A_{j,r}=p^r(s-j)+\frac{p^r-1}{p-1},\qquad
 g_{j,r}\equiv(-1)^r x_j^{p^r}\pmod p.
\]
For \(a_j=\sum_{r\ge0}a_{j,r}p^r\) with \(0\le a_{j,r}<p\), define a lift of \(x_j^{a_j}\) up to sign by
\[
 \widetilde{x_j^{a_j}}=
 \begin{cases}
  \displaystyle\prod_{r\ge0}g_{j,r}^{a_{j,r}},&j<s,\\[4pt]
  x_j^{a_j},&j\ge s.
 \end{cases}
\]
For \(s=0\) every monomial lifts to itself. For a monomial \(x^{\mathbf a}\) with exponent sequence \(\mathbf a=(a_{i,m,j})\), define its lift by
\[
 \widetilde{x^{\mathbf a}}=\prod_{i,m,j}\widetilde{x_{i,m,j}^{a_{i,m,j}}}.
\]
We abbreviate \(\widetilde{x^{\mathbf a}}\) to \(\widetilde x^{\mathbf a}\). Each carry in base \(p\) increases the divisibility bound by one power of \(p\), since \(A_{j,r+1}-pA_{j,r}=1\).

The following identity will allow us to compare the product of the powers of \(p\) supplied by the lifts with the determinant of \([p^s]\) on each homogeneous component.

\begin{lemma}\label{lem:witt-sum}
For \(n\ge0\), put
\[
 \mathcal E_n=\left\{\mathbf a=(a_j)_{j\ge0}\ \middle|\
 a_j\in\ZZ_{\ge0},\ \sum_{j\ge0}p^ja_j=n\right\}.
\]
For every integer \(s\ge0\),
\[
 \sum_{\mathbf a\in\mathcal E_n}\sum_{0\le j<s}
 \bigl((s-j)a_j+v_p(a_j!)\bigr)
 =s\sum_{\mathbf a\in\mathcal E_n}\sum_{j\ge0}a_j.
\]
\end{lemma}

\begin{proof}
Let \(\mathbf e_j\) denote the \(j\)-th standard unit vector. For \(j,r\ge0\) and \(b\ge1\), the map
\[
 \mathbf a\longmapsto\mathbf a-bp^r\mathbf e_j+b\mathbf e_{j+r}
\]
preserves \(\sum_{\ell\ge0}p^\ell a_\ell\) and gives a bijection
\[
 \{\mathbf a\in\mathcal E_n\mid a_j\ge bp^r\}
 \xrightarrow{\sim}
 \{\mathbf a\in\mathcal E_n\mid a_{j+r}\ge b\}.
\]
Summing the cardinalities over \(b\ge1\) gives
\[
 \sum_{\mathbf a\in\mathcal E_n}\left\lfloor\frac{a_j}{p^r}\right\rfloor
 =\sum_{\mathbf a\in\mathcal E_n}a_{j+r}.
\]
Hence Legendre's formula gives
\[
 \begin{aligned}
 &\sum_{\mathbf a\in\mathcal E_n}\sum_{0\le j<s}
 \bigl((s-j)a_j+v_p(a_j!)\bigr)\\
 &\quad=\sum_{\mathbf a\in\mathcal E_n}\sum_{0\le j<s}
 \left((s-j)a_j+\sum_{r\ge1}a_{j+r}\right)\\
 &\quad=s\sum_{\mathbf a\in\mathcal E_n}\sum_{\ell\ge0}a_\ell,
 \end{aligned}
\]
since the coefficient of \(a_\ell\) in the inner sum is \(\max(s-\ell,0)+\min(s,\ell)=s\).
\end{proof}

\begin{theorem}\label{thm:basis}
For a monomial \(x^{\mathbf a}=\prod\limits_{i,m,j}x_{i,m,j}^{a_{i,m,j}}\), put
\begin{equation}\label{eq:nu}
 \nu(\mathbf a)=
  \sum\limits_{i,m}\sum\limits_{j<s_i}
   \left((s_i-j)a_{i,m,j}+\ord(a_{i,m,j}!)\right).
\end{equation}
For each \(N\ge0\), the two families
\[
 \left\{\widetilde{x^{\mathbf a}}\right\}_{\wt(x^{\mathbf a})=N}
 \quad\text{and}\quad
 \left\{p^{-\nu(\mathbf a)}\mathcal T(\widetilde{x^{\mathbf a}})\right\}_{\wt(x^{\mathbf a})=N}
\]
are \(R\)-bases of the weight-\(N\) subspace of \(M(1)_R\), and \(\widetilde{x^{\mathbf a}}\equiv\pm x^{\mathbf a}\pmod{pM(1)_R}\). Moreover,
\[
 J^a=\bigoplus_{\gamma\in L}\bigoplus_{\nu(\mathbf a)\ge a}
 kx^{\mathbf a}e^\gamma\qquad(a\ge0).
\]
\end{theorem}

\begin{proof}
Fix \(i,m\) with \(s=s_i\ge1\), and write \(x_j=x_{i,m,j}\). We first prove the two basis assertions for the \(p\)-typical factor \(R[x_0,x_1,\ldots]\). Since \(F([p^s](w_j))=p^sw_{j+1}=[p^s](F(w_j))\), the two maps commute in ghost coordinates over \(\QQ\), and hence on the polynomial ring over \(R\). The ghost identities give
\[
 p^j[p^s](x_j)=p^s w_j-
 \sum\limits_{\ell<j}p^\ell[p^s](x_\ell)^{p^{j-\ell}}.
\]
Starting with \([p^s](x_0)=p^sx_0\) and using \(\ell+(s-\ell)p^{j-\ell}\ge s\) for \(\ell<j<s\), induction gives
\[
 [p^s](x_j)\in p^{s-j}R[x_0,\ldots,x_j]
 \qquad(0\le j<s).
\]
Fix \(0\le j<s\). If \([p^s](g_{j,r})=p^{A_{j,r}}U\) with \(U\in R[x_0,x_1,\ldots]\), then \eqref{eq:recur} gives
\[
 \begin{aligned}
 [p^s](g_{j,r+1})
 &=p^{(p-1)A_{j,r}}F([p^s](g_{j,r}))-[p^s](g_{j,r})^p\\
 &=p^{pA_{j,r}}(F(U)-U^p)\\
 &\in p^{A_{j,r+1}}R[x_0,x_1,\ldots].
 \end{aligned}
\]
Here we used \(A_{j,r+1}=pA_{j,r}+1\) and \(F(U)\equiv U^p\pmod p\). The latter follows from \(F(x_\ell)\equiv x_\ell^p\pmod p\) for all \(\ell\) and \(R/pR=\mathbb F_p\). Thus \(p^{-A_{j,r}}[p^s](g_{j,r})\in R[x_0,x_1,\ldots]\) for all \(r\ge0\).

Since \(\wt(w_j)=mp^j\) and \(F(w_j)=w_{j+1}\), it follows by working in ghost coordinates over \(\QQ\) that \(F\) multiplies weights by \(p\). Thus \eqref{eq:recur} gives \(\wt(g_{j,r})=mp^{j+r}\) by induction. For \(n\ge0\), let \(\mathcal E_n\) be as in Lemma~\ref{lem:witt-sum} and put
\[
 W_n=\bigoplus\limits_{\mathbf a\in\mathcal E_n}R x^{\mathbf a}.
\]
Then \(W_n\) is the homogeneous component of weight \(mn\) in this factor and is a finite free \(R\)-module. By the definition of the lifts and the congruence \(g_{j,r}\equiv(-1)^r x_j^{p^r}\pmod p\), we have
\[
 \widetilde{x^{\mathbf a}}\in W_n,\qquad
 \widetilde{x^{\mathbf a}}\equiv\pm x^{\mathbf a}\pmod{pW_n}
 \qquad(\mathbf a\in\mathcal E_n).
\]
Fix an ordering of \(\mathcal E_n\) and use it for both the monomials and their lifts. The matrix \(U_n\) whose columns are the coordinates of the lifts in the monomial basis reduces modulo \(p\) to a diagonal matrix with entries \(\pm1\). Hence \(\det U_n\in R^\times\), and the lifts form an \(R\)-basis of \(W_n\). By the preceding divisibility result and the multiplicativity of \([p^s]\), we have \([p^s](\widetilde{x^{\mathbf a}})\in p^{\nu(\mathbf a)}W_n\), where
\[
 \nu(\mathbf a)=\sum\limits_{j<s}\sum\limits_{r\ge0}a_{j,r}A_{j,r}
 =\sum\limits_{j<s}\left((s-j)a_j+v_p(a_j!)\right).
\]
The second equality follows from the formula for \(A_{j,r}\) and Legendre's formula
\[
 v_p(a_j!)=\sum_{k\ge1}\left\lfloor\frac{a_j}{p^k}\right\rfloor
 =\sum_{r\ge0}a_{j,r}\frac{p^r-1}{p-1}.
\]

To prove that the normalized images form a basis, we compute the determinant of \([p^s]|_{W_n}\). Let \(h=|\mathcal E_n|\) and let \(M_n\) be the matrix of \([p^s]|_{W_n}\) in the ordered monomial basis. Since \(w_j=p^jx_j+\sum_{\ell<j}p^\ell x_\ell^{p^{j-\ell}}\), the monomials \(w^{\mathbf a}=\prod_{j\ge0}w_j^{a_j}\), \(\mathbf a\in\mathcal E_n\), form a basis of \(W_n\otimes_R\QQ\). Let \(C_n\) have as columns their coordinates in the original basis. Although \(C_n\) need not be invertible over \(R\), it belongs to \(\operatorname{GL}_h(\QQ)\). Using the same basis in the source and target, we obtain
\[
 \begin{aligned}
 [p^s](w^{\mathbf a})
 &=\prod_{j\ge0}(p^s w_j)^{a_j}
 =p^{s\sum_{j\ge0}a_j}w^{\mathbf a},\\
 C_n^{-1}M_nC_n
 &=\operatorname{diag}\bigl(p^{s\sum_{j\ge0}a_j}\bigr)_{\mathbf a\in\mathcal E_n}.
 \end{aligned}
\]
By Lemma~\ref{lem:witt-sum} and invariance of the determinant under conjugation,
\[
 \begin{aligned}
 b_n:=\sum_{\mathbf a\in\mathcal E_n}\nu(\mathbf a)
 &=s\sum_{\mathbf a\in\mathcal E_n}\sum_{j\ge0}a_j,\\
 \det M_n
 &=\det(C_n^{-1}M_nC_n)
 =\prod_{\mathbf a\in\mathcal E_n}p^{s\sum_{j\ge0}a_j}=p^{b_n}.
 \end{aligned}
\]
Put \(D_n=\operatorname{diag}(p^{\nu(\mathbf a)})_{\mathbf a\in\mathcal E_n}\), and let \(N_n\) have as columns the coordinates of \(p^{-\nu(\mathbf a)}[p^s](\widetilde{x^{\mathbf a}})\) in the original monomial basis. The divisibility proved above gives
\[
 \begin{aligned}
 [p^s](\widetilde{x^{\mathbf a}})&\in p^{\nu(\mathbf a)}W_n
 \qquad(\mathbf a\in\mathcal E_n),\\
 N_n&=M_nU_nD_n^{-1}\in\operatorname{Mat}_h(R).
 \end{aligned}
\]
Since \(\det D_n=p^{\sum_{\mathbf a\in\mathcal E_n}\nu(\mathbf a)}=p^{b_n}\), we have
\[
 \det N_n
 =\frac{\det M_n\det U_n}{\det D_n}
 =\frac{p^{b_n}\det U_n}{p^{b_n}}
 =\det U_n\in R^\times.
\]
Thus \(N_n\in\operatorname{GL}_h(R)\), so its columns form an \(R\)-basis of \(W_n\). The graded \(R\)-automorphism \([-1]\circ[u_i]\) carries this basis to the corresponding basis for \([-d_i]\), since \(s=s_i\) and
\[
 ([-1]\circ[u_i])\bigl(p^{-\nu(\mathbf a)}[p^s](\widetilde{x^{\mathbf a}})\bigr)
 =p^{-\nu(\mathbf a)}[-d_i](\widetilde{x^{\mathbf a}}).
\]

Taking the tensor product over \(i\) and \(m\), we have
\[
 M(1)_R\cong\bigotimes_{i=1}^d
 \bigotimes_{\substack{m\ge1\\p\nmid m}}R[x_{i,m,j}\mid j\ge0].
\]
Since \(\wt(x_{i,m,j})=mp^j\), only factors with \(m\le N\) contribute nontrivially in weight \(N\). For \(s_i=0\) the lifts are the original monomials and \([-d_i]\) is a graded automorphism. Since the lifts and their images under \(\mathcal T\) factor over the individual factors and \(\nu(\mathbf a)\) is additive over these factors by \eqref{eq:nu}, taking tensor products of the two bases in each factor gives the homogeneous \(R\)-bases
\[
 M(1)_R=\bigoplus_{\mathbf a}R\widetilde{x^{\mathbf a}}
 =\bigoplus_{\mathbf a}Ry_{\mathbf a},\qquad
 y_{\mathbf a}=p^{-\nu(\mathbf a)}\mathcal T(\widetilde{x^{\mathbf a}}).
\]
For \(v=\sum_{\gamma\in L}v_\gamma e^\gamma\in V_R\), we have
\[
 v_\gamma=\sum_{\mathbf a}b_{\mathbf a,\gamma}\widetilde{x^{\mathbf a}},
 \qquad
 \mathcal T v_\gamma=\sum_{\mathbf a}
 p^{\nu(\mathbf a)}b_{\mathbf a,\gamma}y_{\mathbf a}.
\]
Since \(\langle v,ce^{-\gamma}\rangle=(\mathcal T v_\gamma,c)_{\rm H}\) for all \(c\in M(1)_R\) and the Hall pairing is perfect in each weight, we obtain
\[
 \begin{aligned}
 \langle v,V_R\rangle\subseteq p^aR
 &\Longleftrightarrow \mathcal T v_\gamma\in p^aM(1)_R
 &&(\forall\,\gamma\in L)\\
 &\Longleftrightarrow p^{\nu(\mathbf a)}b_{\mathbf a,\gamma}\in p^aR
 &&(\forall\,\mathbf a,\gamma).
 \end{aligned}
\]
Consequently,
\[
 \begin{aligned}
 &\{v\in V_R\mid\langle v,V_R\rangle\subseteq p^aR\}\\
 &\qquad=\bigoplus_{\gamma\in L}\bigoplus_{\mathbf a}
 p^{\max\{a-\nu(\mathbf a),0\}}R\widetilde{x^{\mathbf a}}e^\gamma.
 \end{aligned}
\]
Since \(\widetilde{x^{\mathbf a}}\equiv\pm x^{\mathbf a}\pmod{pM(1)_R}\), reduction modulo \(p\) in \eqref{eq:J} gives
\[
 J^a=\bigoplus_{\gamma\in L}\bigoplus_{\nu(\mathbf a)\ge a}
 kx^{\mathbf a}e^\gamma.
\]
\end{proof}

For \(s\ge1\), the first nontrivial lift illustrates the extra factor of \(p\) in \eqref{eq:recur}. Indeed, since \(F(x_0)=x_0^p+px_1\), we have
\[
 g_{0,1}=p^{(p-1)s}F(x_0)-x_0^p
 \equiv -x_0^p\pmod p.
\]
Using \([p^s](x_0)=p^sx_0\) and the commutativity of \(F\) and \([p^s]\), we obtain
\[
 \begin{aligned}
 [p^s](g_{0,1})
 &=p^{ps}\bigl(F(x_0)-x_0^p\bigr)=p^{ps+1}x_1,\\
 [p^s](x_0^p)&=p^{ps}x_0^p.
 \end{aligned}
\]
Thus the lift increases the exponent of \(p\) from \(ps\) to \(ps+1=ps+v_p(p!)\).

\begin{remark}
Fix \(i\) and put \(s=s_i=v_p(d_i)\). The Witt monomials of weight \(N\) in the \(i\)-th symmetric function ring correspond to partitions \(\lambda\vdash N\) via the part multiplicities
\[
 m_n(\lambda)=a_{i,m,j},\qquad n=mp^j,\quad p\nmid m.
\]
Thus the contribution of this ring to \eqref{eq:nu} is
\[
 \sum_{\substack{n\ge1\\v_p(n)<s}}
 \bigl((s-v_p(n))m_n(\lambda)+v_p(m_n(\lambda)!)\bigr)
 =c_{p,s}(\lambda)
\]
in the notation of Evseev~\citep{Evseev}. Since \([-d_i]=[-u_i]\circ[p^s]\) and \([-u_i]\) is a graded \(R\)-automorphism, \([-d_i]\) and \([p^s]\) have the same elementary divisors over \(R\) in weight \(N\), namely \(p^{c_{p,s}(\lambda)}\) for \(\lambda\vdash N\). Hill~\citep{Hill} proved this formula for \(s\le p\), and Evseev~\citep{Evseev} proved it in general. The determinant argument in Theorem~\ref{thm:basis} gives another proof of this formula. The theorem also constructs integral lifts whose reductions modulo \(p\) are the prescribed Witt monomials up to sign. In particular, for each \(a\ge0\), the classes
\[
 \left\{x^{\mathbf a}e^\gamma+J^{a+1}
 \ \middle|\ \nu(\mathbf a)=a,\ \gamma\in L\right\}
\]
form a \(k\)-basis of \(J^a/J^{a+1}\).
\end{remark}

\section{The associated graded vertex algebra}

Put \(S=V/J^1\), and write \(Z^{(a)}=Z\cap J^a\). Denote by \(Z_+\) the part of positive weight of \(Z\).

\begin{lemma}\label{lem:stable}
Every \(J^a\) is stable under all modes of \(V\) and all the \(D^{(n)}\). As a subspace of \(V\), \(J^a\) is spanned by \(z_{-1}v\) with \(z\in Z^{(a)}\) and \(v\in V\). In particular \(J^1=(Z_+)_{-1}V\).
\end{lemma}

\begin{proof}
We first check the integrality required to use the invariant pairing. Over \(\QQ\), the adjoint vertex operator is obtained by inserting
\(e^{zL(1)}(-z^{-2})^{L(0)}\) and replacing \(z\) by \(z^{-1}\). See \citep{LiMu} for the formulation in terms of divided powers. Every coefficient of \(e^{uL(1)}\) preserves \(V_R\). Indeed \(e^\gamma\) is killed by \(L(1)\), and for any lattice vector \(\mu\) one has
\[
 e^{uL(1)} H_\mu(t)e^\gamma
  =(1-ut)^{-(\mu,\gamma)}H_\mu\!\left(\frac{t}{1-ut}\right)e^\gamma .
\]
For \(n\ge1\), the commutator \([L(1),\mu(-n)]=n \mu(1-n)\) gives
\[
 e^{uL(1)}\mu(-n)e^{-uL(1)}
 =\sum\limits_{j=0}^{n}\binom nj u^j \mu(j-n).
\]
In the exponent of \(H_\mu(t)\) the zero mode contributes \(-\mu(0)\log(1-ut)\). For \(a>0\) the coefficient of \(\mu(-a)\) is
\[
 \sum\limits_{n\ge a}\frac{1}{n}\binom na t^nu^{n-a}
 =\frac{1}{a}\left(\frac{t}{1-ut}\right)^a.
\]
All these modes commute, so exponentiating proves the formula. For a product of the series \(H_\mu(t)\) the same calculation contributes one scalar factor for each series. All the binomial coefficients are integral, including those with negative upper index. All weights in \(V_R\) are integers, so the adjoint coefficients are integral as well. For \(v,w\in V_R\) with \(\langle v,V_R\rangle\subseteq p^aR\), invariance gives
\[
 \langle Tv,w\rangle=\langle v,T^*w\rangle\in p^aR,
 \qquad T=x_n\ (x\in V_R,\ n\in\ZZ)
 \quad\text{or}\quad T=D^{(r)}\ (r\ge0).
\]
Indeed, \(T^*w\in V_R\) by the calculation above, since over \(\QQ\) the adjoint of \(D^{(r)}\) is the coefficient of \(u^r\) in \(e^{uL(1)}\). Reducing modulo \(p\) in \eqref{eq:J} gives stability under all modes and translations.

Since \(J^a\) is an ideal and \(Z^{(a)}\subseteq J^a\), we have \((Z^{(a)})_{-1}V\subseteq J^a\). Conversely, for each basis vector \(x^{\mathbf a}e^\gamma\) of \(J^a\) in Theorem~\ref{thm:basis}, put
\[
 z=\prod_{i,m}\prod_{j<s_i}x_{i,m,j}^{a_{i,m,j}},
 \qquad b=\prod_{i,m}\prod_{j\ge s_i}x_{i,m,j}^{a_{i,m,j}}.
\]
Then \(z\in Z\), and by \eqref{eq:nu} its filtration degree is \(\nu(\mathbf a)\ge a\), so \(z\in Z^{(a)}\). By Theorem~\ref{thm:center}\textup{(ii)}, \(x^{\mathbf a}e^\gamma=zb e^\gamma=z_{-1}(b e^\gamma)\). Thus \(J^a=(Z^{(a)})_{-1}V\). Since \(\nu(\mathbf a)\ge1\) if and only if \(z\ne\one\), we have \(Z^{(1)}=Z_+\) and hence \(J^1=(Z_+)_{-1}V\).
\end{proof}

\begin{theorem}\label{thm:graded}
For \(a,b\ge0\), \(u\in J^a\), \(w\in J^b\) and \(n\in\ZZ\), we have \(u_n w\in J^{a+b}\). Write
\[
 \gr_J V=\bigoplus_{a\ge0}J^a/J^{a+1},
 \qquad \gr Z=\gr_J Z=\bigoplus_{a\ge0}Z^{(a)}/Z^{(a+1)}.
\]
The map
\[
 S\otimes_k\gr Z\longrightarrow\gr_J V,\qquad
 \overline v\otimes[z]\longmapsto[z_{-1}v]
 \quad(v\in V,\ z\in Z^{(a)},\ a\ge0)
\]
is an isomorphism of vertex algebras. Here \(\overline v=v+J^1\), \([z]=z+Z^{(a+1)}\) and \([z_{-1}v]=z_{-1}v+J^{a+1}\). With \(S\) in filtration degree zero, the isomorphism preserves weight and filtration degree.
\end{theorem}

\begin{proof}
Since \(\ord((e+f)!)-\ord(e!)-\ord(f!)=\ord\binom{e+f}{e}\ge0\) for \(e,f\ge0\), formula~\eqref{eq:nu} gives \(\nu(\mathbf a+\mathbf b)\ge\nu(\mathbf a)+\nu(\mathbf b)\). Applying this to the monomial bases in Theorem~\ref{thm:basis} and using Theorem~\ref{thm:center}\textup{(ii)}, we obtain \(z_{-1}J^b\subseteq J^{a+b}\) for every \(z\in Z^{(a)}\). For such \(z\) and any \(w\in V\), the nonnegative modes of \(z\) vanish, so the normal product formula gives
\[
 Y(z_{-1}w,t)=Y(z,t)Y(w,t)
 =\sum_{r\ge0}t^r(D^{(r)}z)_{-1}Y(w,t).
\]
Taking the coefficient of \(t^{-n-1}\) on \(v\in J^b\) gives
\[
 (z_{-1}w)_n v=\sum_{r\ge0}(D^{(r)}z)_{-1}(w_{n+r}v).
\]
The sum is finite since \(w_{n+r}v=0\) for all sufficiently large \(r\). As translations preserve \(Z\), Lemma~\ref{lem:stable} gives \(D^{(r)}z\in Z\cap J^a=Z^{(a)}\) and \(w_{n+r}v\in J^b\). Thus each summand lies in \(J^{a+b}\) by the inclusion above. Since the vectors \(z_{-1}w\) span \(J^a\) by the same lemma, \(u_n v\in J^{a+b}\) for all \(u\in J^a\) and \(n\in\ZZ\).

The filtration inclusion just proved makes \(([x]_a)_n[y]_b=[x_ny]_{a+b}\) well defined, where \([x]_a=x+J^{a+1}\) for \(x\in J^a\). The vertex algebra identities descend degree by degree, with vacuum \([\one]_0\) and degree-zero part \(S\). Since \(Z^{(a)}\cap J^{a+1}=Z^{(a+1)}\), inclusion embeds \(\gr Z\) as a central vertex subalgebra. Thus multiplication \(\Phi(\bar v\otimes[z])=[z]_{-1}\bar v\) in \(\gr_J V\) is well defined. For \(z\in Z^{(a)}\), \(z'\in Z^{(b)}\) and \(w,v\in V\), put \(c_r=(D^{(r)}z)_{-1}z'\in Z^{(a+b)}\). Using \([z'_{-1},w_{n+r}]=0\) and Theorem~\ref{thm:center}\textup{(ii)}, we obtain
\[
 (z_{-1}w)_n(z'_{-1}v)
 =\sum_{r\ge0}(D^{(r)}z)_{-1}z'_{-1}(w_{n+r}v)
 =\sum_{r\ge0}(c_r)_{-1}(w_{n+r}v).
\]
Only finitely many terms contribute. Modulo \(J^{a+b+1}\) the right-hand side is the image under \(\Phi\) of the tensor product mode
\[
 (\bar w\otimes[z])_n(\bar v\otimes[z'])
 =\sum_{r\ge0}\overline{w_{n+r}v}\otimes[c_r],
\]
since \([z]_{-r-1}[z']=[c_r]\) and the nonnegative modes of \([z]\) vanish. Thus \(\Phi\) preserves all modes and clearly sends \(\overline{\one}\otimes[\one]\) to \([\one]_0\). By Theorem~\ref{thm:basis}, the classes of \(fe^\gamma\), with \(f\) a monomial in the \(x_{i,m,j}\) for \(j\ge s_i\) and \(\gamma\in L\), form a basis of \(S\). The classes of central monomials of filtration degree \(a\) form a basis of \(Z^{(a)}/Z^{(a+1)}\). Splitting each monomial uniquely at \(j=s_i\) shows that \(\Phi\) maps the resulting tensor basis bijectively onto the basis of \(J^a/J^{a+1}\), preserving weight and filtration degree.
\end{proof}

For \(a=1,2\), the theorem identifies \(J^a/J^{a+1}\) with \(S\otimes_k(Z^{(a)}/Z^{(a+1)})\).
In filtration degree \(1\) the central factor has as a basis the classes of \(x_{i,m,s_i-1}\) for \(s_i\ge1\).
In filtration degree \(2\) it has as a basis the classes of \(x_{i,m,s_i-2}\) for \(s_i\ge2\) and the classes of products of two coordinates of filtration degree \(1\), including squares.

\begin{corollary}\label{cor:gradedcenter}
We have \(Z(\gr_J V)=\gr_J Z\). On each successive quotient \(J^a/J^{a+1}\), the action of \(V\) factors through \(S\), with
\[
 \begin{gathered}
 u_n(\overline v\otimes[c])=((\overline u)_n\overline v)\otimes[c],\\
 u,v\in V,\quad c\in Z^{(a)},\quad a\ge0,\quad n\in\ZZ.
 \end{gathered}
\]
\end{corollary}
\begin{proof}
By Theorem~\ref{thm:graded}, \(y_nJ^a\subseteq J^{a+1}\) for \(y\in J^1\) and \(n\in\ZZ\), so the action factors through \(S\). Under the isomorphism of the same theorem, \(\bar u\) in filtration degree zero corresponds to \(\bar u\otimes\one\), whose vertex operator is \(Y_S(\bar u,t)\otimes\mathrm{id}_{\gr Z}\). This gives the stated action. Write a central vector in \(S\otimes_k\gr Z\) as a finite sum \(\sum_j v_j\otimes b_j\) with the \(b_j\) linearly independent. Then
\[
 (s\otimes\one)_n\Bigl(\sum_j v_j\otimes b_j\Bigr)
 =\sum_j(s_n v_j)\otimes b_j=0
 \qquad(s\in S,\ n\ge0).
\]
Thus each \(v_j\) lies in \(Z(S)=k\one\), since Corollary~\ref{cor:quotcenter} and Lemma~\ref{lem:stable} give \(Z(S)\cong Z/(J^1\cap Z)=Z/Z_+\). Conversely, \(\one\otimes\gr Z\) is the central subalgebra embedded in the proof of Theorem~\ref{thm:graded}.
\end{proof}

\begin{proposition}\label{prop:trunc}
As an algebra under the \((-1)\)-product, \(\gr Z\) is a tensor product of copies of \(k[\xi]/(\xi^p)\). Its generators are the classes of \(x_{i,m,j}^{p^r}\) in the corresponding filtration quotients, for \(p\nmid m\), \(0\le j<s_i\) and \(r\ge0\). The filtration degree of each such generator is
\[
 p^r(s_i-j)+\frac{p^r-1}{p-1},
\]
and its weight is \(mp^{j+r}\). If some \(s_i>0\), the vertex algebra \(\gr Z\) is not finitely generated under multiplication and the translation operators.
\end{proposition}

\begin{proof}
If the exponents are added in base \(p\) without a carry, their filtration degrees add. When a carry replaces \(p\) copies of \(x_{i,m,j}^{p^r}\) by \(x_{i,m,j}^{p^{r+1}}\), the filtration degree of the latter is one greater than \(p\) times that of the former. Thus the product of the corresponding \(p\) classes is zero. The monomials in these generators with all exponents less than \(p\) form the basis given by Theorem~\ref{thm:basis}. This proves the stated relations and the linear independence of these monomials.

Let \((\gr Z)_+\) be the subspace of positive weight. The classes of the above generators form a basis of
\[
 \frac{(\gr Z)_+}{((\gr Z)_+)^2}.
\] It has nonzero subspaces in unbounded filtration degrees. Translation preserves the filtration degree on \(\gr Z\) and the subspace of products. A finite generating set has components in only finitely many filtration degrees and hence cannot generate this space by translations.
\end{proof}

\begin{remark}
When \(p\mid\det L\), Corollary~\ref{cor:hasse} gives a finite set of generators of \(Z\) under multiplication and the translation operators. By Proposition~\ref{prop:trunc}, the classes of these generators in the corresponding filtration quotients do not generate \(\gr Z\) under these operations.
\end{remark}

\begin{theorem}\label{thm:nonsplit}
If \(p\) divides \(\det L\), then for every \(a\ge0\) the exact sequence of \(V\)-modules
\[
 0\longrightarrow J^{a+1}/J^{a+2}\longrightarrow J^a/J^{a+2}
   \longrightarrow J^a/J^{a+1}\longrightarrow0
\]
is nonsplit.
\end{theorem}

\begin{proof}
Choose an index \(i\) with \(s_i>0\) and \(a+1\) distinct positive integers \(m\) prime to \(p\). The corresponding \(x_{i,m,s_i-1}\) have filtration degree \(1\). Let \(u\) be the product of the first \(a\) of them, or \(\one\) if \(a=0\), and let \(z\) be the last one. By \eqref{eq:nu},
\[
 u\in J^a\setminus J^{a+1},\qquad
 z_{-1}u\in J^{a+1}\setminus J^{a+2}.
\]
Since \(z_{-1}J^a\subseteq J^{a+1}\), the mode \(z_{-1}\) acts trivially on \(J^a/J^{a+1}\). Moreover, \(z_{-1}J^{a+1}\subseteq J^{a+2}\). For every \(w\in J^{a+1}\),
\[
 z_{-1}(u+w)+J^{a+2}=z_{-1}u+J^{a+2}\ne0.
\]
Hence no module section exists.
\end{proof}

\begin{remark}
For \(z\in Z^{(1)}\), the mode \(z_{-1}\) acts trivially on each successive quotient \(J^a/J^{a+1}\) and induces the map
\[
 \begin{aligned}
 J^a/J^{a+1}&\longrightarrow J^{a+1}/J^{a+2},\\
 u+J^{a+1}&\longmapsto z_{-1}u+J^{a+2}.
 \end{aligned}
\]
Under Theorem~\ref{thm:graded} this map is multiplication by \(z+Z^{(2)}\) on the central tensor factor.
\end{remark}

\begin{example}\label{ex:rankonefiltration}
For a rank-one lattice \(L=\ZZ\alpha\) with \((\alpha,\alpha)=2p\), all central Witt coordinates are the \(x_{m,0}\) with \(p\nmid m\), each of filtration degree \(1\). The class \(x_{m,0}^p+Z^{(p+2)}\) has filtration degree \(p+1\), whereas \((x_{m,0}+Z^{(2)})^p=0\) in \(Z^{(p)}/Z^{(p+1)}\). In particular,
\[
 x_{m,0}^p\in J^{p+1},\qquad
 x_{m,0}^p\notin ((Z_+)^{p+1})_{-1}V.
\]
The latter space is the linear span of all iterated \((-1)\)-products of \(p+1\) elements of \(J^1\), with arbitrary bracketing. Indeed, the product formula in the proof of Theorem~\ref{thm:graded} preserves a factor from \(Z_+\) for each input from \(J^1\), and multiplication by \(z\in Z_+\) is the mode \(z_{-1}\).

For \(a=0\) in Theorem~\ref{thm:nonsplit}, put \(z=x_{m,0}\). The mode \(z_{-1}\) acts by zero on \(S=V/J^1\), but sends the vacuum class in \(V/J^2\) to the nonzero class of \(z\) in \(J^1/J^2\). Thus the sequence for \(a=0\) does not split.
\end{example}

We now consider whether the quotient map onto \(S\) admits a section that preserves all vertex operator modes.

\begin{theorem}\label{prop:vertex-section}
If \(p\mid\det L\), then the quotient map \(V/J^2\to S\) has no section as a homomorphism of vertex algebras. In particular, \(V\to S\) has no such section.
\end{theorem}

\begin{proof}
Choose \(i\) with \(s_i>0\), and put \(\alpha=e_i\), \(r=p^{s_i-1}\), and \(n=(\alpha,\alpha)-r-1\). By \eqref{eq:exp},
\[
 (e^\alpha)_n e^{-\alpha}=\varepsilon h_r(\alpha),
\]
where \(\varepsilon=\epsilon(\alpha,-\alpha)\). The only Witt coordinate of weight \(r\) in \(H_i(t)\) is \(x_{i,1,s_i-1}\), and it occurs with coefficient \(1\) in \(h_r(\alpha)\). Every other monomial of weight \(r\) uses only coordinates of weights \(mp^j<r\), so each of its factors has \(j\le s_i-2\). By \eqref{eq:nu},
\[
 h_r(\alpha)\equiv x_{i,1,s_i-1}\pmod{J^2},
 \qquad h_r(\alpha)\in J^1\setminus J^2.
\]
Thus the \(n\)th product of the two classes in \(S\) is zero.

Any lifts of these two classes to \(V/J^2\) are represented by \(e^\alpha+u\) and \(e^{-\alpha}+v\) with \(u,v\in J^1\). By Theorem~\ref{thm:graded}, \(u_n v\in J^2\). By Theorem~\ref{thm:basis}, \(J^1\) and \(J^2\) are homogeneous for both the \(L\)-grading and the weight grading. Consider the component of \(L\)-degree zero and weight \(r\) of each mixed term \((e^\alpha)_n v\) and \(u_n e^{-\alpha}\). A component of \(v\) or \(u\) of weight \(N\) contributes in weight
\[
 N+\frac{(\alpha,\alpha)}{2}-n-1
 =N-\frac{(\alpha,\alpha)}{2}+r.
\]
Thus \(N=(\alpha,\alpha)/2\) is necessary, and the \(L\)-degrees of the contributing components of \(v\) and \(u\) must be \(-\alpha\) and \(\alpha\), respectively. The corresponding lowest weight spaces \(ke^{-\alpha}\) and \(ke^\alpha\) each intersect \(J^1\) trivially by Theorem~\ref{thm:basis}. Hence the component of \(L\)-degree zero and weight \(r\) of the \(n\)th product of the two lifts is the nonzero class of \(\varepsilon h_r(\alpha)\) in \(V/J^2\). Since the \(n\)th product in \(S\) is zero, no section can preserve this product. A section of \(V\to S\) would give one of \(V/J^2\to S\) by composition.
\end{proof}

\section{Reductions of classical coset modules}

For \(\beta\in L^*\), let \(V_{\beta+L,k}\) be the reduction modulo \(p\) of the integral form of the classical coset module \citep{HJ}, so that
\[
 V_{\beta+L,k}=k\otimes_R\left(\bigoplus_{\gamma\in\beta+L}M(1)_R e^\gamma\right).
\]
On the summand indexed by \(\gamma\in\beta+L\), formula~\eqref{eq:exp} holds with cocycle factor \(\epsilon(\alpha,\gamma-\beta)\) for \(\alpha\in L\). The powers of \(z\) are integral since \((L,\beta)\subseteq\ZZ\). The action of \(V\) on a quotient of \(V_{\beta+L,k}\) factors through \(S\) if and only if all modes of all elements of \(J^1\) act as zero on that quotient.

\begin{remark}\label{rem:eligiblecosets}
Write \((L^*/L)_{p'}\) for the subgroup of the discriminant group consisting of elements of order prime to \(p\). Let \(\{e_i^*\}_{i=1}^d\) be the basis of \(L^*\) dual to \(\{e_i\}_{i=1}^d\). Then
\[
 L=\bigoplus\limits_{i=1}^d\ZZ d_i e_i^*.
\] If we write \(\beta=\sum\limits_i b_i e_i^*\), the condition \(q_i\mid(e_i,\beta)\) becomes \(q_i\mid b_i\). The classes satisfying these conditions form a subgroup of order \(\prod\limits_i \frac{d_i}{q_i}\). All its elements have order prime to \(p\), so this subgroup is \((L^*/L)_{p'}\). In particular, the condition is independent of the choice of Smith bases and depends only on the coset \(\beta+L\).
\end{remark}

\begin{proposition}\label{prop:coset}
The module \(V_{\beta+L,k}\) has a nonzero quotient on which the action factors through \(S\) if and only if \(\beta+L\in(L^*/L)_{p'}\). Equivalently, the condition is that \(q_i\mid(e_i,\beta)\) for every \(i\). In that case the quotient
\[
        S_\beta=V_{\beta+L,k}/(Z_+)_{-1}V_{\beta+L,k}
\]
is an irreducible weak \(S\)-module. The modules \(S_\beta\) from distinct cosets satisfying this condition are nonisomorphic as weak modules.
\end{proposition}

\begin{proof}
Suppose first that \(q_i\mid(e_i,\beta)\) for every \(i\). Then \(q_i\mid(e_i,\gamma)\) for all \(\gamma\in\beta+L\). In Lemma~\ref{lem:osc}, the last two factors in the formula for \(\Phi_{\gamma,P}(H_i(t))\) are again series in \(t^{q_i}\). The calculation with \(P_i\) in the proof of Theorem~\ref{thm:center}\textup{(ii)} therefore gives
\[
 Y_{V_{\beta+L,k}}(c,z)(b e^\gamma)=(D(z)c)b e^\gamma
 \qquad(c\in Z,\ b\in M(1)_k).
\]
In particular,
\[
 (Z_+)_{-1}V_{\beta+L,k}=\bigoplus_{\gamma\in\beta+L} Z_+M(1)_k e^\gamma.
\]
This is a submodule since central modes commute with all modes of \(V\). By the polynomial change of variables in the proof of Theorem~\ref{thm:center}\textup{(i)}, the quotient is nonzero and the polynomial factor in each summand is
\[
 M(1)_k/Z_+M(1)_k=k[h_{a\cdot q_i}(e_i)\mid 1\le i\le d,\ a\ge1].
\]
All modes of \(Z_+\) vanish on the quotient because \(D^{(r)}Z_+\subseteq Z_+\) for every \(r\ge0\). Thus the normal product formula on the quotient gives
\[
 Y_{S_\beta}(c_{-1}w,z)={:}Y_{S_\beta}(c,z)Y_{S_\beta}(w,z){:}=0
 \qquad(c\in Z_+,\ w\in V).
\]
By Lemma~\ref{lem:stable}, all modes of \(J^1\) therefore vanish on \(S_\beta\). Since \(Z_+\subseteq J^1\), every quotient map from \(V_{\beta+L,k}\) to a module annihilated by all modes of \(J^1\) factors through \(S_\beta\).

Now suppose that \(q_i\nmid(e_i,\beta)\) for some \(i\). Let \(b_i\) be the least nonnegative residue of \((e_i,\beta)\) modulo \(q_i\), and write \(b_i=\sum\limits_{\ell=0}^{s_i-1}b_{i,\ell}p^\ell\), with \(0\le b_{i,\ell}<p\). Choose \(j<s_i\) with \(b_{i,j}\ne0\). Put \(r=p^j\). Since \(r<q_i\), we have \(h_r(e_i)=c_{i,r}\in Z_+\subseteq J^1\). For every \(\gamma\in\beta+L\),
\[
 (1+X)^{(e_i,\gamma)}\equiv(1+X)^{b_i}\pmod{X^{q_i}}
 \quad\text{in }k[[X]],
\]
since \((1+X)^{q_i}=1+X^{q_i}\). This also covers negative values of \((e_i,\gamma)\). For \(P=\prod\limits_{a=1}^l H_{\mu_a}(w_a)\) as in Lemma~\ref{lem:osc}, we have
\[
 \prod\limits_{a=1}^l
 \left(\frac{1-w_a/(z+t)}{1-w_a/z}\right)^{(e_i,\mu_a)}
 \equiv1\pmod{t^{q_i}}.
\]
Moreover, \(H_i(z+t)/H_i(z)\) contains no negative powers of \(z\) and has constant term \(1\) in \(t\). Since \(r<q_i\), the coefficient of \(t^rz^{-r}\) comes entirely from
\[
 \left(1+\frac{t}{z}\right)^{(e_i,\gamma)}.
\] We obtain
\[
 (c_{i,r})_{r-1}=\binom{b_i}{r}\operatorname{id}_{V_{\beta+L,k}}.
\]
Since \((1+X)^{p^\ell}=1+X^{p^\ell}\) in \(k[X]\), we have
\[
 \binom{b_i}{p^j}=[X^{p^j}]\prod\limits_{\ell=0}^{s_i-1}(1+X^{p^\ell})^{b_{i,\ell}}
 =b_{i,j}\ne0\quad\text{in }k.
\]
Hence no nonzero quotient can be an \(S\)-module.

When the divisibility condition holds, let \(W\) be a nonzero submodule of \(S_\beta\). Since \(E^+(-\alpha,z)\) fixes \(Z\), formula~\eqref{eq:exp} descends to \(S_\beta=\bigoplus_{\gamma\in\beta+L}M_k e^\gamma\) with cocycle factor \(\epsilon(\alpha,\gamma-\beta)\). Lemma~\ref{lem:separate} with \(A=k\) gives \(e^\delta\in W\) for some \(\delta\in\beta+L\). Taking the coefficient of the lowest power of \(z\) gives
\[
 (e^\alpha)_{-(\alpha,\delta)-1}e^\delta
 =\epsilon(\alpha,\delta-\beta)e^{\delta+\alpha}\in W
 \qquad(\alpha\in L).
\]
Thus \(e^\gamma\in W\) for every \(\gamma\in\beta+L\). By Huang and Jing~\citep{HJ}, the integral coset module is generated from \(e^\beta\) by the modes of \(Y(e^{\pm e_i},z)\), \(1\le i\le d\). These spanning expressions pass to the reduction and then to its quotient. Thus \(W=S_\beta\). For \(\beta=0\) this proves that \(S\) is simple, with no restriction to graded ideals.

Finally, suppose that \(\varphi:S_\beta\to S_{\beta'}\) is an isomorphism of weak \(S\)-modules. For \(\gamma\in\beta+L\), write \(\varphi(e^\gamma)=\sum_{\delta\in F}b_\delta e^\delta\), where \(F\subseteq\beta'+L\) is finite and nonempty and \(0\ne b_\delta\in M_k\). Choose \(M\ge1\) with \(p^M>\max_{\delta\in F}\deg b_\delta\). As in the proof of Lemma~\ref{lem:separate}, both \(E^+(\mp p^M\alpha,z)\) fix every \(b_\delta\) for each \(\alpha\in L\). In each of the two expressions \(Y(e^{\pm p^M\alpha},z)\varphi(e^\gamma)\), the terms with the lowest powers of \(z\) arising from distinct \(\delta\) cannot cancel, since the indices \(\delta\pm p^M\alpha\) remain distinct. As \(\varphi\) preserves the modes annihilating a given vector, comparison of the lowest powers of \(z\) on \(\varphi(e^\gamma)\) and \(e^\gamma\) gives
\[
 p^M\min_{\delta\in F}(\alpha,\delta)=p^M(\alpha,\gamma),
 \qquad
 -p^M\max_{\delta\in F}(\alpha,\delta)=-p^M(\alpha,\gamma).
\]
Thus \((\alpha,\delta)=(\alpha,\gamma)\) for every \(\alpha\in L\) and \(\delta\in F\). Nondegeneracy over \(\QQ\) gives \(F=\{\gamma\}\), so \(\beta+L=\beta'+L\).
\end{proof}

\begin{example}\label{ex:rankonecoset}
For a rank-one lattice \(L=\ZZ\alpha\) with \((\alpha,\alpha)=2p^s\), write \(\beta=\frac{b\alpha}{2p^s}\in L^*\). Since \((\alpha,\beta)=b\), the criterion in Proposition~\ref{prop:coset} is \(p^s\mid b\). Modulo \(L\), the classes satisfying this condition are represented by \(\beta=0\) and \(\beta=\frac{\alpha}{2}\). These two classes form \((L^*/L)_{p'}\), and the corresponding quotients are irreducible and nonisomorphic.

For a coset which fails the criterion take \(p=3\), \(s=1\), \(\beta=\frac{\alpha}{6}\). Here \(b=1\), \(q=3\) and \(r=1\). For every \(n\in\ZZ\), \((\alpha,\beta+n\alpha)=1+6n\). Thus
\[
 c_1=h_1(\alpha)\in J^1,\qquad
 (c_1)_0=\binom{1}{1}\operatorname{id}_{V_{\beta+L,k}}=\operatorname{id}_{V_{\beta+L,k}}.
\]
This mode must vanish on any \(S\)-module quotient, so the only such quotient is zero.
\end{example}

\section{Graded extensions of the simple quotient}

We consider \(\ZZ\)-graded \(V\)-modules that are bounded below and have finite-dimensional homogeneous subspaces. The homomorphisms preserve the grading. For homogeneous \(a\), the mode \(a_n\) has degree \(\wt a-n-1\). Write \(M\langle h\rangle_j=M_{j-h}\) and take Yoneda extensions in this category. Set \(J=J^1\) and \(Q=Z_+/Z_+^2\), where the square is taken in the ordinary commutative algebra \(Z\).

To lift the vacuum in an extension, we use the following consequence of the module Jacobi identity. On a graded module \(E\), let \(\pi_g\) denote projection onto \(E_g\). In an ordered product, expand each power of a difference in nonnegative powers of the variable occurring later in the order.

For integral \(l\), we keep the difference \(x-y\) fixed when reversing the order. More precisely,
\[
\begin{aligned}
 \iota_{x,y}(x-y)^l
 &=\sum\limits_{r\ge0}(-1)^r\binom lr x^{l-r}y^r,\\
 \iota_{y,x}(x-y)^l
 &=(-1)^l\sum\limits_{r\ge0}(-1)^r\binom lr y^{l-r}x^r .
\end{aligned}
\]
Thus the second expansion includes the sign from \(x-y=-(y-x)\). For three variables the subscript of \(\iota\) lists the variables in the order of the vertex operators from left to right. We expand each factor according to the relative order of its variables.

\begin{lemma}\label{lem:three}
Let \(u\in E_0\), \(E_j=0\) for \(j<0\), and \(\mu_1,\mu_2,\mu_3\in L\). The expression
\[
 \prod\limits_{i<j}(x_i-x_j)^{-(\mu_i,\mu_j)}
 \pi_g Y_E(e^{\mu_1},x_1)Y_E(e^{\mu_2},x_2)Y_E(e^{\mu_3},x_3)u
\]
is a Laurent polynomial with coefficients in \(E_g\). This Laurent polynomial is unchanged if we permute the vertex operators and expand the product \(\prod\limits_{i<j}(x_i-x_j)^{-(\mu_i,\mu_j)}\) in the corresponding order.
\end{lemma}
\begin{proof}
For \(\mu,\nu\in L\) put \(l=-(\mu,\nu)\). By \eqref{eq:exp} we have \(t^lY(e^\mu,t)e^\nu\in V[[t]]\), and hence \((e^\mu)_{l+j}e^\nu=0\) for every \(j\ge0\). The residue form of the module Jacobi identity gives
\[
\begin{aligned}
 &\iota_{x,y}(x-y)^l Y_E(e^\mu,x)Y_E(e^\nu,y)
 -\iota_{y,x}(x-y)^l Y_E(e^\nu,y)Y_E(e^\mu,x)\\
 &\qquad=\sum\limits_{j\ge0}
 Y_E((e^\mu)_{l+j}e^\nu,y)\,\partial_y^{(j)}\bigl(x^{-1}\delta(y/x)\bigr)=0.
\end{aligned}
\]
Here \(\partial_y^{(j)}\) denotes the Hasse derivative and \(\delta(t)=\sum\limits_{m\in\ZZ}t^m\). For \(l<0\) the two expansions of the scalar factor need not coincide. It is the difference of the two products above that vanishes.

We check finiteness for an arbitrary order, denoting the variables in that order by \(x,y,z\), the respective weights by \(w_x,w_y,w_z\), and the powers of the three differences by \(l_{xy},l_{xz},l_{yz}\). For a nonzero term \(x^a y^b z^c\) in the product of the vertex operators on \(u\), the two intermediate vectors have degrees \(w_z+c\) and \(w_y+w_z+b+c\). Since \(E_j=0\) for \(j<0\), both degrees are nonnegative. With expansion indices \(r,s,t\ge0\) for the pairs \(xy,xz,yz\), respectively, the final exponents satisfy
\[
 A=a+l_{xy}+l_{xz}-r-s,\quad
 B=b+l_{yz}+r-t,\quad C=c+s+t .
\]
In particular,
\[
 s+t\le C+w_z,\qquad
 r+s\le B+C-l_{yz}+w_y+w_z .
\]
For fixed \(A,B,C\) there are finitely many triples \(r,s,t\), each determining \(a,b,c\) and hence all three modes. If the first two operators are interchanged, the first bound controls the two factors involving the last variable. If the last two are interchanged, the second bound controls the two factors involving the first variable. In each case these factors have the same expansions on both sides. Fixing their indices, we can apply the preceding Jacobi identity to the adjacent pair, with the remaining mode acting on the appropriate side. Summing the finitely many contributions proves invariance under each adjacent interchange.

Put each variable last in turn. Its exponent is then at least the negative of its weight. Write \(\sigma=\mu_1+\mu_2+\mu_3\). Since the resulting vectors lie in \(E_g\) and each difference contributes its prescribed power to the total degree, the sum of the three exponents is \(g-\frac{1}{2}(\sigma,\sigma)\). Subtracting the lower bounds for the other two exponents gives an upper bound for each exponent. The common series is therefore a Laurent polynomial.
\end{proof}

\begin{lemma}\label{lem:vacuumlift}
Let \(h\ge0\) and consider a short exact sequence of graded \(V\)-modules
\begin{equation}\label{eq:extension}
 0\longrightarrow S\langle h\rangle\longrightarrow E
 \overset{\rho}{\longrightarrow}S\longrightarrow0 .
\end{equation}
For every \(v\in E_0\) with \(\rho(v)=\one\), the map \(a\mapsto a_{-1}v\) is a graded \(V\)-module homomorphism lifting the quotient map \(V\to S\).
\end{lemma}
\begin{proof}
Fix \(\alpha\in L\) and put \(w_\alpha=\frac{1}{2}(\alpha,\alpha)\). Since \(v\in E_0\), the grading gives, for each \(j\ge0\),
\[
 U_j(z)=\pi_j Y_E(e^\alpha,z)v
       =z^{j-w_\alpha}(e^\alpha)_{w_\alpha-j-1}v .
\]
Take \(0\le g<w_\alpha\) and put \(U(z)=U_g(z)\). Since \(Y_S(e^\alpha,z)\one\in S[[z]]\) and \(g-w_\alpha<0\), the coefficient of \(U(z)\) lies in \(\ker\rho\). We prove that \(U(z)=0\).

Choose any \(\beta\in L\) and \(P_0=p^M>g\). Put \(\gamma=P_0\beta\), \(\ell=(\gamma,\gamma)\), \(b=(\gamma,\alpha)\). Since \(H_{\pm\gamma}(t)=H_{\pm\beta}(t)^{P_0}\), we have \(D^{(r)}e^{\pm\gamma}=[t^r]H_{\pm\gamma}(t)e^{\pm\gamma}=0\) for \(0<r<P_0\). The module translation identity
\[
 \partial_x^{(r)}Y_E(e^{\pm\gamma},x)=Y_E(D^{(r)}e^{\pm\gamma},x)
\]
forces every exponent in these vertex operators to be divisible by \(P_0\). Indeed, for any integer \(n\), \((1+t)^n\equiv(1+t)^{n\bmod P_0}\pmod{t^{P_0}}\). Their weights are also multiples of \(P_0\), so all their modes preserve degrees modulo \(P_0\).

Set \(K(x,y)=(x-y)^\ell Y_E(e^\gamma,x)Y_E(e^{-\gamma},y)\) and \(K_{ij}(x,y)=\pi_i K(x,y)|_{E_j}\). These blocks are Laurent polynomials on each input. Indeed, take \((\mu,\nu)=(\gamma,-\gamma)\) in the formula for two vertex operators derived from the Jacobi identity in the proof of Lemma~\ref{lem:three}. Then \(l=\ell\), so the two orders agree. Putting each variable last bounds its exponent below by \(-j-\frac{\ell}{2}\), and the sum of the exponents is \(i-j\). More explicitly, the coefficient of \(x^a y^c\) in the product of the two vertex operators changes degree by \(\ell+a+c\). Each term of \((x-y)^\ell\) adds \(\ell\) to the total exponent. Thus
\[
 K_{ij}(Tx,Ty)=T^{i-j}K_{ij}(x,y),\qquad B_j(x,y)=K_{jj}(x,y).
\]

Apply Lemma~\ref{lem:three} with \((\mu_1,\mu_2,\mu_3)=(\gamma,-\gamma,\alpha)\) and \(u=v\). Let \(P(T)\) be the Laurent polynomial obtained by substituting \(Tx,Ty,z\) for \(x_1,x_2,x_3\), respectively. The factor apart from \((Tx-Ty)^\ell\) is
\[
 (Tx-z)^{-b}(Ty-z)^b.
\]
In the order \(Y_E(e^\alpha,z)Y_E(e^\gamma,Tx)Y_E(e^{-\gamma},Ty)\) the powers of \(-z\) cancel, giving
\[
 \begin{aligned}
 P(T)&=\left(1-\frac{Tx}{z}\right)^{-b}
        \left(1-\frac{Ty}{z}\right)^b\\
 &\quad\times\sum\limits_{j\ge0}T^j\pi_g Y_E(e^\alpha,z)K_{j0}(x,y)v .
 \end{aligned}
\]
The first two factors have only nonnegative powers of \(T\) and constant term \(1\). Here we inserted the projections \(\pi_j\) after the pair acted on \(v\). For each \(n\ge0\), only \(0\le j\le n\) can contribute to \([T^n]P(T)\). In particular, \([T^0]P(T)=\pi_g Y_E(e^\alpha,z)B_0(x,y)v\).

In the order \(Y_E(e^\gamma,Tx)Y_E(e^{-\gamma},Ty)Y_E(e^\alpha,z)\), the powers of \(Tx,Ty\) in the two leading terms give \((x/y)^{-b}\). We obtain
\[
 \begin{aligned}
 P(T)&=(x/y)^{-b}
        \left(1-\frac{z}{Tx}\right)^{-b}
        \left(1-\frac{z}{Ty}\right)^b\\
 &\quad\times\sum\limits_{\substack{j\ge0\\j\equiv g\pmod{P_0}}}
      T^{g-j}K_{gj}(x,y)U_j(z).
 \end{aligned}
\]
Indeed \(K_{gj}=0\) unless \(j\equiv g\pmod{P_0}\). Since \(0\le g<P_0\), every such \(j\) is at least \(g\). Both binomial series have only nonpositive powers of \(T\). Thus for each \(n\ge0\), only \(g\le j\le g+n\) can contribute to \([T^{-n}]P(T)\). These bounds and the finiteness of the blocks justify both coefficient calculations.

By the lemma these are expansions of the same Laurent polynomial. The first contains no negative powers of \(T\) and the second no positive powers. Taking the constant term in each, with \(U_g=U\), gives
\begin{equation}\label{eq:detect}
 \pi_g Y_E(e^\alpha,z)B_0(x,y)v=(x/y)^{-b} B_g(x,y)U(z).
\end{equation}

On the degree \(j<P_0\) subspace of the summand indexed by \(\delta\) in either end term of \eqref{eq:extension}, \(B_j\) acts by \(\epsilon(\gamma,-\gamma)(x/y)^{(\gamma,\delta)}\). Indeed, the weight of the polynomial factor is less than \(P_0\), so both \(E^+(-\gamma,x)\) and \(E^+(\gamma,y)\) in \eqref{eq:exp} fix the input polynomial. By \eqref{eq:shiftH}, the factor \((1-y/x)^{-\ell}\) from \(E^+(-\gamma,x)H_{-\gamma}(y)\) cancels with \(x^{-\ell}(x-y)^\ell\). Only the constant term of \(H_\gamma(x)H_{-\gamma}(y)\) survives projection. The sign follows from the cocycle identity
\[
 \epsilon(-\gamma,\delta)\epsilon(\gamma,\delta-\gamma)
 =\epsilon(\gamma,-\gamma)\epsilon(0,\delta)=\epsilon(\gamma,-\gamma).
\]

Consequently every coefficient of \(B_0v-\epsilon(\gamma,-\gamma)v\) lies in the degree-zero kernel. For \(h>0\) this difference is zero. For \(h=0\) each coefficient lies on the vacuum line and is annihilated by \(\pi_g Y_E(e^\alpha,z)\). Write
\[
 U(z)=\sum\limits_{\delta\in L} U_\delta(z)
\]
according to the \(L\)-grading of \(\ker\rho\cong S\langle h\rangle\). By \eqref{eq:detect} and the action of \(B_g(x,y)\) on the kernel, we obtain
\[
 \sum\limits_{\delta\in L} U_\delta(z)
 =\sum\limits_{\delta\in L}(x/y)^{(\gamma,\delta-\alpha)}U_\delta(z).
\]
Comparing the components indexed by \(\delta\) gives
\[
 \bigl(1-(x/y)^{P_0(\beta,\delta-\alpha)}\bigr)U_\delta(z)=0.
\]
If \(U_\delta(z)\ne0\), the linear independence of Laurent monomials implies \(P_0(\beta,\delta-\alpha)=0\) in \(\ZZ\). Since \(\beta\in L\) is arbitrary and the lattice pairing is nondegenerate, \(\delta=\alpha\). The summand indexed by \(\alpha\) in the kernel has lowest degree \(w_\alpha+h>g\). Thus \(U(z)=0\).

For \(0\le n<w_\alpha\), take \(g=w_\alpha-n-1\). Then \(U_g(z)=0\) gives \((e^\alpha)_n v=0\). For \(n\ge w_\alpha\), the vector \((e^\alpha)_n v\) lies in \(E_{w_\alpha-n-1}=0\) because \(h\ge0\). Since \(V\) is generated by \(e^{\pm e_i}\), \(1\le i\le d\), the iterate identity used in the proof of Lemma~\ref{lem:center-invariants} gives \(a_n v=0\) for every \(a\in V\), \(n\ge0\). Applying the same iterate identity on \(E\) with outer mode \(-1\), we obtain for \(a,b\in V\) and \(m\in\ZZ\)
\[
 \begin{aligned}
 (a_m b)_{-1}v
 &=\sum\limits_{j\ge0}(-1)^j\binom mj
 \bigl(a_{m-j}b_{j-1}v-(-1)^m b_{m-1-j}a_jv\bigr)\\
 &=a_m b_{-1}v .
 \end{aligned}
\]
Thus \(a\mapsto a_{-1}v\) commutes with all modes. It preserves degrees since \(v\in E_0\), and \(\rho(a_{-1}v)=a_{-1}\one\) in \(S\).
\end{proof}

We now compute the extension groups.

\begin{theorem}\label{thm:ext}
For every integer \(h\) there is a \(k\)-linear isomorphism
\[
 \operatorname{Ext}^1_{V,\mathrm{gr}}(S,S\langle h\rangle)
 \cong
 \begin{cases}
 Q_{|h|}^*,&h\ne0,\\
 0,&h=0 .
 \end{cases}
\]
For \(h\ne0\) the dimension is \(\#\{i\mid s_i>v_p(|h|)\}\).
\end{theorem}
\begin{proof}
Put \(I_2=(Z_+^2)_{-1}V\). The product formula in the proof of Theorem~\ref{thm:graded} gives \(J_nJ\subseteq I_2\) for every \(n\), since \(D^{(r)}Z_+\subseteq Z_+\). Conversely \(I_2\) is spanned by \(c_{-1}u\) with \(c\in Z_+\), \(u\in J\). By the decomposition \(M(1)_k\cong Z\otimes_k M_k\) in Section~4, multiplication induces the following isomorphism of graded \(V\)-modules:
\[
 S\otimes_k Q\longrightarrow J/I_2,\qquad
 \bar v\otimes[c]\longmapsto c_{-1}v+I_2.
\]
Indeed \(c_{-1}\) commutes with every mode, so \(V\) acts on the first factor. Every homomorphism \(f:J\to S\langle h\rangle\) vanishes on \(I_2\), since \(f(c_{-1}u)=c_{-1}f(u)=0\) for \(c\in Z_+\) and \(u\in J\). A homogeneous map of \(V\)-modules from \(S\) to itself is determined by the image of the vacuum, which must be in \(Z(S)=k\one\). Hence
\[
 \operatorname{Hom}_{V,\mathrm{gr}}(J,S\langle h\rangle)\cong Q_h^*.
\]
For \(h\ge0\), push out \(0\to J\to V\to S\to0\) along such maps. This gives a linear map into the extension group. Its kernel consists of restrictions of maps from \(V\), all of which vanish on \(J\) since \(c_{-1}\) acts trivially on the target for \(c\in Z_+\). For any extension \eqref{eq:extension}, restrict the lift of Lemma~\ref{lem:vacuumlift} to \(J\). The resulting pushout admits a morphism to \(E\) that induces the identity on both end terms. Hence the two extensions are equivalent. This proves surjectivity, including the case of zero shift, where \(Q_0=0\).

For negative shifts we use graded duality. Li and Mu~\citep{LiMu} construct the contragredient module over an algebraically closed field of odd characteristic. Over our prime field we apply Griffin~\citep{Griffin}. Let \(M\) be a graded module over a M\"obius vertex algebra. Suppose that both the algebra and the module are bounded below and that the homogeneous subspaces of \(M\) are finite-dimensional. The graded dual \((M')_j=(M_j)^*\) has the module action
\[
 \langle Y_{M'}(a,z)\lambda,u\rangle
 =\langle\lambda,Y_M(e^{zL(1)}(-z^{-2})^{\deg}a,z^{-1})u\rangle,
\]
and the evaluation map \(M\to M''\) is an isomorphism. Here \((-z^{-2})^{\deg}\) acts by the indicated power on each weight space. Shifting to nonnegative degrees does not change the formula, and evaluation is an isomorphism in each degree by finite dimensionality.

To check the hypotheses on \(V\), use the divided powers of \(L(1)\) from Lemma~\ref{lem:stable}, those of \(L(-1)\) from creation, and the integral binomial operators \(\binom{-2\deg}{r}\) on the weight spaces. They preserve \(V_R\), so the relations of the divided powers over \(\QQ\), their action on the vacuum and the covariance identity
\[
 e^{tL(1)}Y(a,x)e^{-tL(1)}
 =Y\left(e^{t(1-tx)L(1)}(1-tx)^{-2\deg}a,\frac{x}{1-tx}\right)
\]
hold after reduction of each coefficient. This gives the required M\"obius structure on \(V\) even when the conformal vector is not in \(V_R\). The formula for the contragredient action uses the divided powers on \(V\) alone. For any \(h\in\ZZ\), consider an extension of \(S\) by \(S\langle h\rangle\) with middle term \(E\). Both end terms vanish below \(\min(0,h)\), and
\[
 \dim_k E_j=\dim_k S_{j-h}+\dim_k S_j<\infty .
\]
The finiteness follows from positive definiteness of \(L\) and finite rank in each weight space of \(M(1)_R\). Thus the same lower bound holds for \(E\), and taking duals in each degree is exact. For every shift \(r\),
\[
 (M\langle r\rangle)'_j=(M_{j-r})^*=(M'\langle r\rangle)_j.
\]
The action formula uses only the weight of the input from \(V\), so these identifications are \(V\)-linear. In particular we may shift a lower bounded module to nonnegative degrees when applying the double dual statement.

The reduced form on \(V\) has radical \(J\). Its induced symmetric form on \(S\) is nondegenerate in each weight. Define \(\eta:S\to S'\) by \(\eta(u)(w)=\langle u,w\rangle_S\). For homogeneous \(a\in V\), invariance gives
\[
\begin{aligned}
 \eta(Y_S(a,z)u)(w)
 &=\langle u,Y_S(e^{zL(1)}(-z^{-2})^{\deg}a,z^{-1})w\rangle_S\\
 &=(Y_{S'}(a,z)\eta(u))(w).
\end{aligned}
\]
Thus \(\eta\) is a graded \(V\)-module isomorphism. If \(\mathrm{ev}_S:S\to S''\) denotes evaluation, symmetry gives \(\eta'\mathrm{ev}_S=\eta\).

For an extension with inclusion \(i:S\langle h\rangle\to E\) and projection \(\rho:E\to S\), duality first gives
\[
 0\longrightarrow S'\overset{\rho'}{\longrightarrow} E'
 \overset{i'}{\longrightarrow} S'\langle h\rangle\longrightarrow0 .
\]
Shift by \(-h\) and identify the ends by \(\eta\). The resulting extension is
\[
 0\longrightarrow S\langle-h\rangle
 \xrightarrow{(\rho'\eta)\langle-h\rangle} E'\langle-h\rangle
 \xrightarrow{\eta^{-1}(i'\langle-h\rangle)} S\longrightarrow0 .
\]
Equivalent extensions give equivalent dual extensions. Repeating the construction with \(-h\) cancels the shifts. Naturality of evaluation gives the isomorphism \(\mathrm{ev}_E\) on the middle term, and \(\eta'\mathrm{ev}_S=\eta\) makes both end maps identities under the chosen identifications.

To form the Baer sum of two extensions, take their direct sum, pull back along the diagonal of the quotient and push out along addition on the submodule. Exact duality interchanges pullbacks and pushouts and takes the diagonal to addition and conversely. Since pullback on the quotient and pushout on the submodule commute up to equivalence, the dual of a Baer sum represents the sum of the dual classes.
For \(\lambda\in k\), duality takes pushout along multiplication by \(\lambda\) to pullback along multiplication by \(\lambda\). These give the same scalar action on extension classes. Indeed, for the extension with maps \(i\) and \(\rho\), put \(T=S\langle h\rangle\). The map from the pushout to the pullback given by
\[
 \begin{gathered}
 \frac{T\oplus E}{\{(\lambda u,-i(u))\mid u\in T\}}
 \longrightarrow \{(y,s)\in E\oplus S\mid \rho(y)=\lambda s\},\\
 [u,x]\longmapsto(i(u)+\lambda x,\rho(x))
 \end{gathered}
\]
induces the identity on both ends. This proves \(k\)-linearity and reduces \(h<0\) to \(-h>0\).
Finally, for \(h\ne0\), Theorem~\ref{thm:center}\textup{(i)} gives a basis of \(Q_{|h|}\) consisting of the classes of the \(c_{i,|h|}\) with \(q_i\nmid |h|\). Since \(q_i=p^{s_i}\), this condition is equivalent to \(s_i>v_p(|h|)\).
\end{proof}

\begin{corollary}\label{cor:recover}
Let \(a_r=\dim_k\operatorname{Ext}^1_{V,\mathrm{gr}}(S,S\langle p^r\rangle)\) for \(r\ge0\). Write \((L^*/L)_p\) for the \(p\)-primary part of the discriminant group \(L^*/L\). Then
\[
 (L^*/L)_{p}\cong
 \bigoplus\limits_{r\ge0}(\ZZ/p^{r+1}\ZZ)^{a_r-a_{r+1}},
 \qquad
 v_p(\det L)=\sum\limits_{r\ge0}a_r .
\]
\end{corollary}
\begin{proof}
Theorem~\ref{thm:ext} gives \(a_r=\#\{i\mid s_i>r\}\). Hence
\[
 a_r-a_{r+1}=\#\{i\mid s_i=r+1\},\qquad
 \sum\limits_{r\ge0}a_r=\sum\limits_i s_i.
\]
By the Smith normal form,
\((L^*/L)_p\cong\bigoplus\limits_{i:\,s_i>0}\ZZ/p^{s_i}\ZZ\) and \(\det L=\prod\limits_i d_i\).
\end{proof}

We now determine how the integral filtration of \(V\) induces a filtration on the extension groups in Theorem~\ref{thm:ext}. For \(h\in\ZZ\), write \(E(h)=\operatorname{Ext}^1_{V,\mathrm{gr}}(S,S\langle h\rangle)\). For \(a\ge0\), let \(E_a(h)\) consist of the classes in \(E(h)\) for which the action of \(V\) on the middle term \(M\) factors through \(V/J^{a+1}\). Equivalently, \(u_n M=0\) for all \(u\in J^{a+1}\) and \(n\in\ZZ\).

Since \(J^{a+1}\subseteq J^1\), both \(S\) and \(S\langle h\rangle\) are modules over \(V/J^{a+1}\). Restriction along the quotient map \(V\to V/J^{a+1}\) induces a \(k\)-linear injection
\[
 \operatorname{Ext}^1_{V/J^{a+1},\mathrm{gr}}(S,S\langle h\rangle)
 \longrightarrow E(h)
\]
with image \(E_a(h)\). Indeed, restriction preserves the Baer sum and scalar multiplication. Since the quotient map is surjective, every \(V\)-module map between two such middle terms is \(V/J^{a+1}\)-linear. Thus two extensions that are equivalent over \(V\) are already equivalent over \(V/J^{a+1}\).

\begin{theorem}\label{prop:detect}
For every integer \(h\), the subspaces \(E_a(h)\), \(a\ge0\), form an increasing filtration of \(E(h)\) with \(E_0(h)=0\) and \(E_a(h)=E(h)\) for all sufficiently large \(a\). For \(h\ne0\), the isomorphism constructed in the proof of Theorem~\ref{thm:ext} restricts to an isomorphism
\[
 E_a(h)\cong
 \left(\left(Z_+/(Z_+^2+Z^{(a+1)})\right)_{|h|}\right)^*
 \subseteq Q_{|h|}^* .
\]
In particular, for \(j=v_p(|h|)\) we have
\[
 \begin{aligned}
 \dim_k E_a(h)&=\#\{i\mid j<s_i\le j+a\},\\
 \dim_k\bigl(E_a(h)/E_{a-1}(h)\bigr)&=\#\{i\mid s_i=j+a\}\qquad(a\ge1).
 \end{aligned}
\]
\end{theorem}
\begin{proof}
The case \(h=0\) follows from \(E(0)=0\). Suppose first that \(h>0\) and put \(T=S\langle h\rangle\). By the proof of Theorem~\ref{thm:ext}, each class in \(E(h)\) is represented by the pushout of \(0\to J\to V\to S\to0\) along a unique \(f\in\operatorname{Hom}_{V,\mathrm{gr}}(J,T)\). In the middle term
\[
 M=\frac{T\oplus V}{\{(f(u),-u)\mid u\in J\}},
\]
write \(i(t)=[t,0]\) and \(v=[0,\one]\). Then
\[
 u_{-1}v=[0,u]=i(f(u))\qquad(u\in J).
\]
Thus membership in \(E_a(h)\) implies \(f(J^{a+1})=0\). Conversely, if \(f\) vanishes on \(J^{a+1}\), push out
\[
 0\longrightarrow J/J^{a+1}\longrightarrow V/J^{a+1}
   \longrightarrow S\longrightarrow0
\]
along the induced map \(J/J^{a+1}\to T\). Since \([0,w]=i(f(w))=0\) for \(w\in J^{a+1}\), the map \([t,x]\mapsto[t,x+J^{a+1}]\) identifies \(M\) with the middle term of this pushout. Hence the action on \(M\) factors through \(V/J^{a+1}\).

Recall that \(I_2=(Z_+^2)_{-1}V\). By Lemma~\ref{lem:stable}, \(J^{a+1}=(Z^{(a+1)})_{-1}V\). Under the isomorphism \(S\otimes_k Q\to J/I_2\) given by \(\bar v\otimes[c]\mapsto c_{-1}v+I_2\), we therefore have
\[
 (J^{a+1}+I_2)/I_2
 \cong S\otimes_k\bigl((Z^{(a+1)}+Z_+^2)/Z_+^2\bigr).
\]
Thus \(E_a(h)\) corresponds to
\[
 \{\lambda\in Q_h^*\mid \lambda([c])=0\text{ for all }c\in (Z^{(a+1)})_h\}
 \cong \left(\left(Z_+/(Z_+^2+Z^{(a+1)})\right)_h\right)^* .
\]
For \(a=1\), Theorem~\ref{thm:graded} gives \(Z_+^2\subseteq Z^{(2)}\), so \(I_2\subseteq J^2\). By the preceding paragraph, \(E_1(h)\) is the image of the pushout map \(\operatorname{Hom}_{V,\mathrm{gr}}(J/J^2,T)\to E(h)\) for \(0\to J/J^2\to V/J^2\to S\to0\).

For \(h<0\) we check that the duality used in the proof of Theorem~\ref{thm:ext} preserves the condition on the middle term. For \(r\ge0\), write \(L(1)^{(r)}\) for the coefficient of \(t^r\) in \(e^{tL(1)}\). On \(V_R\) we have
\[
 \langle L(1)^{(r)}u,w\rangle=\langle u,D^{(r)}w\rangle .
\]
Both operators preserve \(V_R\) by the proof of Lemma~\ref{lem:stable}. Thus if \(\langle u,V_R\rangle\subseteq p^{a+1}R\), then \(\langle L(1)^{(r)}u,V_R\rangle\subseteq p^{a+1}R\). Reducing modulo \(p\) in \eqref{eq:J} gives \(L(1)^{(r)}J^{a+1}\subseteq J^{a+1}\).
For \(u\in J^{a+1}\) homogeneous of weight \(d\), the contragredient action on the graded dual \(M'\) of the middle term \(M\) satisfies
\[
 \langle u_n\lambda,m\rangle
 =(-1)^d\sum\limits_{r=0}^{d}
 \langle\lambda,(L(1)^{(r)}u)_{2d-n-r-2}m\rangle
 \qquad(n\in\ZZ,\ \lambda\in M',\ m\in M).
\]
Since \(J^{a+1}\) is graded by weight, all modes of its elements vanish on \(M'\) whenever they vanish on \(M\). The converse follows from \(M\cong M''\). Since a shift does not change the action, the isomorphism \(E(h)\cong E(-h)\) given by graded duality and the shift \(-h\) restricts to \(E_a(h)\cong E_a(-h)\).

For \(h\ne0\), write \(|h|=mp^j\) with \(m\ge1\), \(p\nmid m\) and \(j\ge0\). Since \(Z_+^2\) is spanned by the monomials of total degree at least two in the variables \(x_{i,m',j'}\) of \(Z\), the classes \([x_{i,m,j}]\) with \(j<s_i\) form a basis of \(Q_{|h|}\). By Theorem~\ref{thm:basis}, \(x_{i,m,j}\) has filtration degree \(s_i-j\), and the kernel of the natural map
\[
 Q_{|h|}\longrightarrow \left(Z_+/(Z_+^2+Z^{(a+1)})\right)_{|h|}
\]
is spanned by the classes with \(s_i-j\ge a+1\). Thus the images of the remaining classes form a basis of the quotient. Under the isomorphism of Theorem~\ref{thm:ext}, \(E_a(h)\) is spanned by the elements of \(Q_{|h|}^*\) dual to the classes with \(1\le s_i-j\le a\), equivalently \(j<s_i\le j+a\). For \(a\ge1\), the new indices are precisely those with \(s_i=j+a\). This proves both dimension formulas. The index sets increase with \(a\), from the empty set at \(a=0\) to all indices with \(j<s_i\) for sufficiently large \(a\).
\end{proof}

In the notation of Corollary~\ref{cor:recover}, Theorem~\ref{prop:detect} with \(h=1\) gives
\[
 \dim_k\bigl(E_r(1)/E_{r-1}(1)\bigr)=\#\{i\mid s_i=r\}=a_{r-1}-a_r
 \qquad(r\ge1).
\]
Thus the filtration of \(E(1)\) gives another description of \((L^*/L)_p\),
\[
 (L^*/L)_p\cong
 \bigoplus\limits_{r\ge1}(\ZZ/p^r\ZZ)^{\dim_k(E_r(1)/E_{r-1}(1))}.
\]

\begin{example}\label{ex:mixed}
Let \(L\) have Gram matrix \(\operatorname{diag}(2p,2p^2)\). Then \(s_1=1\) and \(s_2=2\). By Corollary~\ref{cor:hasse}, \(c_{1,1},c_{2,1},c_{2,p}\) form a minimal set of generators of the center under multiplication and the translation operators. Theorem~\ref{prop:detect} gives
\[
 \begin{array}{c|ccc}
 |h| & 1 & p & p^2\\ \hline
 \dim_k E_1(h)&1&1&0\\
 \dim_k E_2(h)&2&1&0\\
 \dim_k E(h)&2&1&0
 \end{array}.
\]
For \(h=1\), the classes of \(c_{1,1}\) and \(c_{2,1}\) form a basis of \(Q_1\). Since \(c_{i,1}=x_{i,1,0}\), their filtration degrees are \(1\) and \(2\), respectively. The extension class corresponding to the second dual basis vector lies in \(E_2(1)\setminus E_1(1)\). Thus the action on the middle term factors through \(V/J^3\) but does not factor through \(V/J^2\).
\end{example}

\section*{Use of artificial intelligence}

The main ideas are the author's. OpenAI's ChatGPT was used to discuss proof approaches, check selected arguments and calculations, and assist with English translation and editing. The author takes full responsibility for the manuscript.

\end{document}